\documentclass[12pt,letterpaper]{article}

\usepackage{amssymb,amsthm}
\usepackage[left=0.9in,top=0.9in,right=0.9in,bottom=0.9in]{geometry}
\usepackage{mathtools}
\usepackage{hyperref}
\usepackage{cleveref}
\usepackage{graphicx}
\usepackage{enumitem} 
\usepackage{tikz}
\usetikzlibrary{decorations.pathreplacing}

\newtheorem{thm}{Theorem}[section]
\newtheorem{cor}[thm]{Corollary}
\newtheorem{defn}[thm]{Definition}
\newtheorem{prop}[thm]{Proposition}
\newtheorem{lem}[thm]{Lemma}
\newtheorem{lemma}[thm]{Lemma}
\newtheorem{claim}[thm]{Claim}

\newtheorem{quest}[thm]{Question}

\newtheorem{rem}[thm]{Remark}

\newtheorem*{recalledprop}{Proposition~\ref{stability annoying tree case}}
\newtheorem*{recalledlem}{Lemma~\ref{very large degree}}
\hypersetup{
	colorlinks,
	citecolor=blue,
	filecolor=blue,
	linkcolor=blue,
	urlcolor=blue,
	linktocpage
}

\setlist[enumerate]{itemsep=2ex, topsep=2ex} 
\setlist[itemize]{itemsep=2ex, topsep=2ex}

\newcommand{\Prob}{\mathbb{P}}
\newcommand{\R}{\mathbb{R}}

\newcommand{\N}{\mathbb{N}}

\newcommand{\E}{\mathbb{E}}
\newcommand{\al}{\alpha}
\newcommand{\be}{\beta}
\newcommand{\gam}{\gamma}

\newcommand{\ep}{\varepsilon}

\newcommand{\del}{\delta}
\newcommand{\Del}{\Delta}

\newcommand{\half}{\frac{1}{2}}
\newcommand{\quart}{\frac{1}{4}}

\newcommand{\sm}{\setminus}
\newcommand{\sub}{\subseteq}

\renewcommand{\b}[1]{\mathbf{#1}}

\newcommand{\mr}[1]{\mathrm{#1}}

\newcommand{\Fc}
{\color{purple}
}

\newcommand{\Var}{\mr{Var}}

\newcommand{\vol}{\mathrm{vol}}

\title{What are the Possible Values of the Conductance of a Graph?}

\author{Michal Bassan\thanks{Department of Statistics, University of Oxford, michal.bassan@stats.ox.ac.uk} \and Dániel G. Simon\thanks{HUN-REN Alfréd Rényi Institute of Mathematics, dgsimon@renyi.hu}\thanks{Institute of Mathematics, Eötvös Loránd University} 
	\and Fiona Skerman\thanks{Department of Mathematics, Uppsala University, fiona.skerman@math.uu.se.}
	\and Sam Spiro\thanks{Department of Mathematics and Statistics, Georgia State University, sspiro@gsu.edu.}}
\date{\today}

\begin{document}
	
	\maketitle
	
	\begin{abstract}
		
		The conductance $h_G$ of a graph $G$ (also known as its Cheeger constant) is a well-studied parameter of a graph in mathematics and computer science.  We study the previously unexplored  problem of determining the possible values that $h_G$ can achieve.  We show that every rational in $[0,\frac{5}{9}]$ is achievable as a conductance and that for any $\varepsilon>0$, only finitely many rationals in $(\frac{5}{9}+\varepsilon,1]$ are achievable.   We further show that every large graph with conductance close to $\frac{5}{9}$ must be close in edit distance to $K_{3,n-3}$, and that no graph has conductance in $(\frac{3}{4},1)$, which is best possible by considering $h_{K_3}=1$ and $h_{K_5}=\frac{3}{4}$.

	\end{abstract}

	\section{Introduction}
	One of the most fundamental parameters in both combinatorics and theoretical computer science is the \textit{conductance} (also sometimes called the \textit{Cheeger constant}) of a graph.
	
	To define this precisely, given a finite simple graph $G$ without isolated vertices and a non empty proper subset of vertices $S\sub V(G)$, we let $e_G(S,\overline{S})$ denote the number of edges between $S$ and its complement $\overline{S}:=V(G)\sm S$, and we define the volume of $S$ by $\vol_G(S)=\sum_{v\in S} \deg_G(v)$; we will often omit these subscript $G$'s whenever the underlying graph is clear from context.  Finally,  we define the conductance of $S$ by
	\[h_G(S)=\frac{e(S,\overline{S})}{\min\{\vol(S),\vol(\overline{S})\}},\]
	and we define the conductance of $G$ by
	\[h_G=\min_{S\ne \emptyset,V(G)} h_G(S).\]
	Here and throughout the paper we consider graphs without isolated vertices since $h_G(S)$ is undefined if $S$ is an isolated vertex, and similarly we will always be considering finite simple graphs.
	
	The conductance $h_G$ gives control over a number of important properties of $G$ such as the convergence of random walks~\cite{jerrum1988conductance}, community detection~\cite{kannan2004clusterings}, spectral gaps~\cite{alon1985lambda1,chung1997spectral}, and expansion properties~\cite{alon1986eigenvalues,hoory2006expander}.  In this paper we focus not on studying what the conductance $h_G$ says about a graph $G$, but rather on the following seemingly unexplored question. 
	
	\begin{quest}\label{main question}
		What are the possible values that $h_G$ can take for a graph $G$?
	\end{quest}
	
	\Cref{main question} can be viewed as part of a larger trend in combinatorics of studying the possible values that a given combinatorial parameter can take on.  Examples of this include studying the possible number of spanning trees that an $n$-vertex graph can have \cite{alon2025spanning,chan2024spanning,jain2026size}, the possible exponents that can appear as growth rates of Tur\'an numbers of graphs \cite{bukh2018rational,conlon2026proof,conlon2021more,english2025rational,kang2021rational}, and the possible curvatures of Apollonian circle packings \cite{bourgain2011proof}. 
	
	Regarding which values can be achieved as the conductance of a graph; a natural guess after some thought is that ``most'' rational values in $[0,\frac{1}{2}]$ should be realizable as $h_G$ for some graph $G$ while ``few'' rationals in $[\frac{1}{2},1]$ should be.   One reason to suspect this cutoff around $\half$ is a result of Alon's~\cite{alon1997edge} which proves that every $n$-vertex $d$-regular graph with $n$ large in terms of $d$ satisfies $h_G\le \half-\Omega(d^{-1/2})$, and this in particular means regular graphs with $n$ large in terms of $d$ can not achieve conductance values above $\half$.  Further evidence comes from the following new result which gives a slightly weaker bound on $h_G$ compared to that of Alon but does not have any constraint on $G$ being regular or large. Here and throughout $\Del(G)$ denotes the maximum degree of a graph.
	\begin{prop}\label{prop:degbound}
		Every graph $G$ without isolated vertices has
		\[h_G\le \half+4\sqrt{\frac{\Del(G)}{e(G)}}.\]
	\end{prop}
	As such, only graphs with maximum degree proportional to $e(G)$ can hope to have conductance much larger than $\half$.
	This observation was also noted by Kheetan and Mj~\cite{khetan2018cheeger}, and our Proposition~\ref{prop:degbound} is an extension of their Lemma~4.4. 
	
	Another piece of evidence towards $\half$ being a cutoff is that this is true for well-studied variants of the conductance of a graph.  Specifically, for a graph $G$ and non empty strict subset $S\sub V(G)$ we define
	\[\hat{h}_G(S)=\frac{e(S,\overline{S}) e(G)}{\vol(S) \vol(\overline{S})},\]
	and define the \textit{modified conductance} of $G$ by
	\[\hat{h}_G=\min_{S:0<\vol(S)<\vol(G)} \hat{h}_G(S).\]
	This version of the conductance\footnote{In the literature the modified conductance is more commonly defined to be $2\hat{h}_G$; we changed this normalization so that $h_G$ and $\hat{h}_G$ both take values in $[0,1]$ and hence are easier to compare.} appears in various papers on graph theory and Markov chains \cite{acan2020connectivity,fountoulakis2008evolution,jerrum1988conductance,kannan1995isoperimetric,sinclair1989approximate} due in part to it sometimes being a more natural parameter to relate between expansion and Markov chains, and also because the lack of a minimum in the definition of $\hat{h}_G(S)$ can make it simpler to compute.  It is not difficult to see that we always have $\half h_G\le \hat{h}_G\le h_G$, so the behavior of $\hat{h}_G$ very closely matches that of $h_G$.  For this modified conductance parameter we show its cutoff point of achievable values occurs exactly at $\frac{1}{2}$.
	
	\begin{prop}[Possible Modified Conductance Values]\label{modified conductance}
		Let $\hat{\mathcal{A}}$ denote the set of rationals $\frac{p}{q}$ such that there exists a graph $G$ without isolated vertices with $\hat{h}_G=\frac{p}{q}$.
		\begin{itemize}
			\item[(i)] We have $\frac{p}{q}\in \hat{\mathcal{A}}$ for every rational $\frac{p}{q}\in [0,\frac{1}{2}]$.
			\item[(ii)] For every $\ep>0$, the set  $\hat{\mathcal{A}}\cap (\frac{1}{2},\frac{1}{2}+\ep)$ is infinite.
			\item[(iii)]  For every $\ep>0$, the set $\hat{\mathcal{A}}\cap (\frac{1}{2}+\ep,1]$ is finite.
		\end{itemize}
	\end{prop}
	
	Similarly, Khetan and Mj~\cite{khetan2018cheeger} showed that a fractional version of conductance is at most $\half$ for all graphs $G$ without isolated vertices. This led them to ask \cite[Remark 4.5]{khetan2018cheeger}
	whether there is
	an infinite sequence of graphs (apart from star graphs) $G_1, G_2, \ldots$ with conductance $h_{G_n}\geq 1/2+\Omega(1)$. 

	All the evidence above suggests that $\half$ should be the threshold for when most values should be realizable as the conductance of a graph.  Surprisingly, it turns out that the true cutoff is slightly higher.
	
	\begin{thm}[Possible Conductance Values]\label{above 5/9}
		Let $\mathcal{A}$ denote the set of rationals $\frac{p}{q}$ such that there exists a graph $G$ without isolated vertices with $h_G=\frac{p}{q}$.
		\begin{itemize}
			\item[(i)] We have $\frac{p}{q}\in \mathcal{A}$ for every rational $\frac{p}{q}\in [0,\frac{5}{9}]$.
			\item[(ii)] For every $\ep>0$, the set  $\mathcal{A}\cap (\frac{5}{9},\frac{5}{9}+\ep)$ is infinite.
			\item[(iii)]  For every $\ep>0$, the set $\mathcal{A}\cap (\frac{5}{9}+\ep,1]$ is finite.
		\end{itemize}
	\end{thm}
	We note that \Cref{above 5/9}(i) answers the question noted above from Khetan and Mj~\cite{khetan2018cheeger} in a very strong form since this immediately gives an infinite sequence of graphs with conductance arbitrarily close to $\frac{5}{9}$. 
	
	The intuition for why the strange value $\frac{5}{9}$ shows up is that $K_{3,n-3}$ has conductance $\frac{5}{9}+o(1)$.  Going beyond this, we show the stronger fact that every large graph with conductance near $\frac{5}{9}$ must look like $K_{3,n-3}$ as measured by edit distance. 
	
	To this end, we say that two $n$-vertex graphs $G,H$ are within edit distance $k$ of each other if one can add and delete at most $k$ edges from $G$ to obtain a graph which is isomorphic to $H$, and we say $G,H$ are at edit distance greater than $k$ if they are not within edit distance $k$ of each other.
	
	\begin{thm}[Stability Near 5/9]\label{stability of K3n}
		For all $\ep>0$ there exists some $\del,n_0>0$ such that if $G$ is an $n$-vertex graph without isolated vertices which has $n\ge n_0$ and which is at edit distance greater than $\ep n$ from $K_{3,n-3}$, then either $h_G\le \frac{5}{9}-\del$ or $G$ is a star.
	\end{thm}
	
	\Cref{above 5/9} to a large extent solves \Cref{main question} in full.  However, it does lend itself to several new problems, such as determining more precisely the sporadic rationals in $(\frac{5}{9},1]$ which are realizable as the conductance of a graph.  For example, it is easy to check that both $G=K_3$ and $G=K_{1,n}$ have $h_G=1$, showing that this largest possible value is achievable.  If one looks at data for small graphs, one observes that $h_{K_5}=\frac{3}{4}$ and that seemingly no other graph $G\ne K_3,K_{1,n}$ has conductance larger than this.  And indeed, using different proof techniques we show that no graph can have conductance between these two values.
	
	\begin{prop}\label{above 3/4}
		No graph $G$ without isolated vertices has $h_G\in (\frac{3}{4},1)$.
	\end{prop}

\begin{figure}
		\centering
		\includegraphics[scale=0.8]{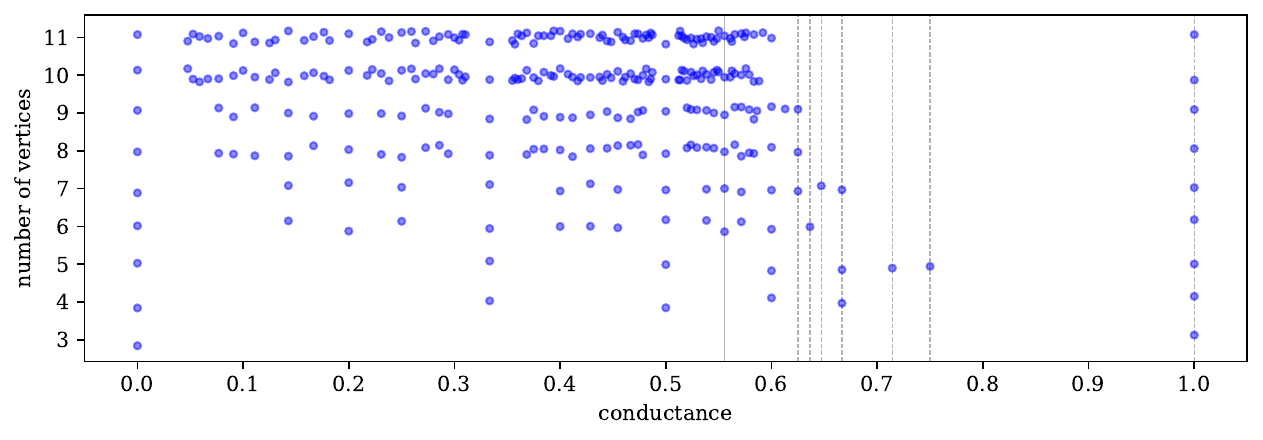}
		\caption{The values of conductance for graphs on up to $10$ vertices. The solid vertical line is drawn at 5/9.  The dashed vertical lines listed in decreasing order are drawn at $1$, $3/4$, $5/7$, $2/3$, $11/17$, $7/11$, $5/8$;  
			these are the seven largest 
			values for the conductance observed for graphs on up $10$ vertices. 
			The noise in the $y$-values of the co-ordinates is for visualization only.}\label{fig.calcs}
	\end{figure}

	One can alternatively state \Cref{above 3/4} as saying that any graph with $h_G<1$ in fact has $h_G\le \frac{3}{4}$ with this bound of $\frac{3}{4}$ being best possible for $G=K_5$. Based on computing conductances for graphs on at most $10$ vertices (see Figure~\ref{fig.calcs}), we believe the next gaps may be as follows.
	
	\begin{quest}
		Is it the case that no graph $G$ without isolated vertices has $h_G\in (\frac{2}{3},\frac{5}{7})\cup (\frac{5}{7},\frac{3}{4})$?
	\end{quest}
	The bound $\frac{5}{7}$ would be best possible by considering $K_5$ minus an edge.   
	The bound $\frac{2}{3}$ would be best possible by considering a number of graphs: $K_4$, $K_5$ with any two edges deleted, $K_5$ with a triangle deleted (i.e.\ $K_{1,1,3}$), and $K_7$.  Because of these many different examples, the $2/3$ bound may be difficult to establish.

	To close, we briefly note for which graphs the remaining conductances highlighted in Figure~\ref{fig.calcs}, (i.e. $11/17$, $7/11$, $5/8$), are achieved. The value $11/17$ is the conductance of $K_7$ minus an edge. The value $7/11$ is the conductance of $K_6$ minus a triangle (i.e.\ $K_{1,1,1,3}$).
	The value $5/8$ is the conductance of $K_7$ minus any two edges, $K_7$ minus a triangle, $K_8$ minus $K_5$ (i.e.\ $K_{1,1,1,5}$), and~$K_9$.

	\textbf{Organization}.  We construct graphs with given conductances in \Cref{sec:conductances}, proving \Cref{above 5/9}(i) and (ii).  Our main technical tool of heavy-light partitions is introduced in \Cref{sec:tools} whereupon we prove \Cref{above 5/9}(iii) and \Cref{stability of K3n} conditional on us being able to solve the problem for two sporadic types of graphs.  In \Cref{sec:large-maximum} we handle these two sporadic types, showing that in fact their conductances are as small as $\half+o(1)$.  To keep the paper as concise as possible, we have deferred the proofs of the auxiliary results Propositions~\ref{prop:degbound}, \ref{modified conductance}, and \ref{above 3/4} to appendices \ref{app: modified conductance} and \ref{app: balanced partitions}.
	
	\textbf{Notation and Conventions}.  All graphs which we consider from this point onward are assumed to be without isolated vertices.  This implies the relationship
	\[\frac{v(G)}{2}\le e(G)\le \binom{v(G)}{2}.\]
	In particular, any assumption of $v(G)$ being sufficiently large implies the same for $e(G)$ and vice versa; we will often use this observation without further comment.
	
	We adopt the notation $e(S):=e(S,S)$.   In this way, for $S$ with $0<\vol(S)\le e(G)$ we obtain
	\[h_G(S)=\frac{e(S,\overline{S})}{\vol(S)}=1-\frac{2 e(S)}{\vol(S)},\]
	and we will often use this formulation of $h_G(S)$ without comment.

	\section{Conductance Constructions}\label{sec:conductances}

	In this section we prove parts $(i)$ and $(ii)$ of \Cref{above 5/9}.  In subsection \ref{sec: above 5/9} we prove part $(i)$ by constructing a graph with conductance $\frac{p}{q}$ for every rational $\frac{p}{q}\in [0,\frac{5}{9}]$. In subsection \ref{section: above 5/9 part two} we prove part $(ii)$ by constructing $(G_{i})_{i\in \N}$ an infinite family of graphs whose conductance value converges (strictly) from above to $\frac{5}{9}$.

	\subsection{Proof of \Cref{above 5/9}(i)}\label{sec: above 5/9}
	Our constructions for conductances in the range $[0,\frac{5}{9}]$ will involve attaching leaves to a given graph.  We show that such leaves play nicely with optimal cut sets $S$, and for this we rely on the following simple Lemma.
	
	\begin{lem}\label{equals 1}
		If $G$ is a graph without isolated vertices with $h_G=1$, then either $G\cong K_3$ or $G\cong K_{1,t}$ for some $t$.
	\end{lem}
	
	This result is straightforward; see for example \cite[Remark 2.1]{modexpansion} for a proof.  We now state our result around adding leaves.
	
	\begin{lem}\label{lem:condleaves}
		Let $G$ be a graph without isolated vertices and $S\sub V(G)$ with $S\ne \emptyset,V(G)$ satisfying $h_G=h_G(S)$.  If $G$ is not a star and if $u$ is a leaf of $G$ whose unique neighbor $v$ lies in $S$, then $u$ lies in $S$.
	\end{lem}
	\begin{proof}
		Assume for contradiction that this was not the case.  First note that $h_G(S)=h_G<1$ by \Cref{equals 1} since $G$ is not a star by hypothesis and also not $K_3$ since $G$ has a leaf.  The statement $h_G(S)<1$ is equivalent to
		\[\min(\vol(S),\vol(\overline{S}))>e(S,\overline{S})\ge 1,\]
		with the last inequality using $u\notin S$ and $v\in S$.  Using these inequalities together with the inequality $\frac{x-1}{y-1}<\frac{x}{y}$ which is valid for $y>x\ge 1$, we find
		$$\begin{aligned} h_{G}(S\cup \{u\})&=\frac{e(S\cup\{u\},\overline{S\cup\{u\}})}{\min\{\vol(S\cup\{u\}), \vol(\overline{S\cup\{u\}}) \}} \\&\leq \frac{e(S,\overline{S})-1}{\min(\vol(S), \vol(\overline{S}))-1}\\&<\frac{e(S,\overline{S})}{\min(\vol(S), \vol(\overline{S}))}= h_G(S)=h_G.
		\end{aligned}$$
		That $h_G(S\cup \{u\})<h_G$ contradicts the definition of $h_G$, proving the result.
	\end{proof}
	
	We now provide two lemmas giving our desired conductance values, with the first lemma handling smaller values and the second larger.
	
	\begin{lem}\label{lem:atmost1/2}
		For every rational $\frac{p}{q}\in [0,\frac{1}{2}]$ there exists a graph $G$ without isolated vertices with $h_G=\frac{p}{q}$.
	\end{lem}
	\begin{proof}
		The cycle graph on 4 vertices has $h_G=\frac{1}{2}$, so from now on we may assume $\frac{p}{q}<\frac{1}{2}$.
		
		Create a graph $G$ the following way: Take the disjoint union of a sufficiently large clique $K_n$ and a star $K_{1,q-p}$ with center vertex $c$ and add $2p$ edges from $c$ to vertices of $K_n$; see Figure \ref{fig:condconst1}.  We show that $h_G=\frac{p}{q}$ whenever $n$ is even and sufficiently large in terms of $p,q$.

		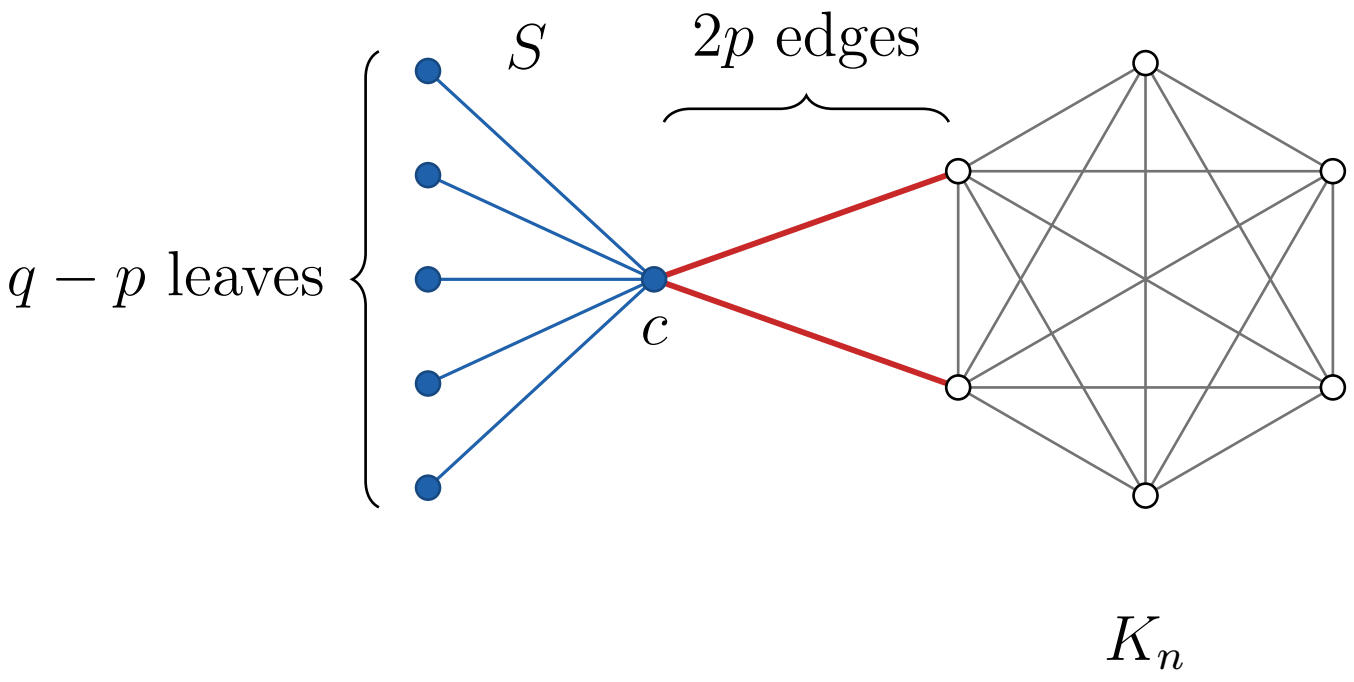
\begin{figure}
			\centering
			\begin{tikzpicture}[scale=1.3]
				\definecolor{starblue}{RGB}{31,97,171}
				\definecolor{joinred}{RGB}{200,40,40}
				\definecolor{edgegrey}{RGB}{115,115,115}
				\tikzstyle{vertex}=[circle, draw=black, fill=white, line width=0.5pt,
				inner sep=0pt, minimum size=4.5pt]
				\tikzstyle{bluevertex}=[vertex, draw=starblue!75!black, fill=starblue]
				
				\coordinate (c)  at (1.15,0);
				\coordinate (q1) at (0,1.06);
				\coordinate (q2) at (0,0.53);
				\coordinate (q3) at (0,0);
				\coordinate (q4) at (0,-0.53);
				\coordinate (q5) at (0,-1.06);
				\coordinate (p1) at (3.65,1.1);
				\coordinate (p2) at (4.603,0.55);
				\coordinate (p3) at (2.697,0.55);
				\coordinate (p4) at (2.697,-0.55);
				\coordinate (p5) at (4.603,-0.55);
				\coordinate (p6) at (3.65,-1.1);
				
				\foreach \a/\b in {1/2, 1/3, 1/4, 1/5, 1/6, 2/3, 2/4, 2/5, 2/6,
					3/4, 3/5, 3/6, 4/5, 4/6, 5/6}
				\draw[edgegrey, line width=0.5pt] (p\a) -- (p\b);
				
				\foreach \i in {1,2,3,4,5}
				\draw[starblue, line width=0.6pt] (q\i) -- (c);
				\draw[joinred, line width=1.1pt] (c) -- (p3);
				\draw[joinred, line width=1.1pt] (c) -- (p4);
				
				\foreach \i in {1,2,3,4,5}
				\node[bluevertex] at (q\i) {};
				\foreach \i in {1,2,3,4,5,6}
				\node[vertex] at (p\i) {};
				\node[bluevertex] at (c) {};
				
				\draw[decorate, decoration={brace, amplitude=5pt}, line width=0.5pt]
				(-0.25,-1.16) -- (-0.25,1.16) node[midway, left=6pt] {$q-p$ leaves};
				\draw[decorate, decoration={brace, amplitude=5pt}, line width=0.5pt]
				(1.2,0.8) -- (2.65,0.8) node[midway, above=6pt] {$2p$ edges};
				
				\node[above=6pt] at (0.5,0.8) {$S$};
				\node[below] at (1.15,-0.08) {$c$};
				\node        at (3.65,-1.85) {$K_n$};
			\end{tikzpicture}\caption{The star-clique construction with the optimal vertex set $S$ in blue. The set $S$ is the vertex $c$ together with $q-p$ leaves. See Lemma~\ref{lem:atmost1/2}.}
			\label{fig:condconst1}
		\end{figure}

		First take $S=V(K_{1,q-p})$. Since $n$ is sufficiently large,  $2q=\vol(S)\le \half \vol(G)=\frac{n(n-1)}{2}+p+q$. Therefore $$h_G\le h_G(S)=\frac{e(S,\overline{S})}{\vol(S)}=\frac{2p}{2q}=\frac{p}{q}.$$ 
		
		For the lower bound on 
		$h_G$, fix any $S\sub V(G)$ to be a set of volume $\vol(S)\le \half \vol(G)$ with $h_G(S)=h_G$.  Let $k:=|S\cap V(K_n)|$.  It is not difficult to show that if $k=0$ (i.e.\ if $S\sub V(K_{1,q-p})$) then $h_G(S)\ge \frac{p}{q}$, since in particular \Cref{lem:condleaves} implies we only need to consider the case that either $S=V(K_{1,q-p})$, or that $S$ is a set of leaves not using $c$.  As such we may assume for the sake of contradiction that $k\ge 1$ from now on.
		
		We claim that $k\le \frac{n}{2}$.  Indeed, if $k\ge \frac{n+1}{2}$ then
		$$\vol(S)\geq k(n-1)\geq \frac{(n+1)(n-1)}{2}> \frac{n(n-1)}{2}+p+q=\half \vol(G),$$
		where the last inequality holds for $n\geq 2p+2q+1$.  This contradicts $\vol(S)\le \half \vol(G)$, so we must have $k\le \frac{n}{2}$.
		
		We next bound the relevant terms appearing in $h_G(S)$. First, 
		$$e(S,\overline{S})\geq k(n-k)$$ since this is how many edges are in the cut restricted to $K_n$.  To upper bound $\vol(S)$, we may assume worst case that $S$ contains the whole star and that each of the $2p$ edges joining $c$ to the clique are in $S$, giving $$\vol(S)\leq k(n-1)+2p+2q.$$
		
		Recalling our assumption $0<\frac{1}{2}-\frac{p}{q}:=\ep$ at the start of proof and using $k\le \frac{n}{2}$ yields $$h_G=h_G(S)=\frac{e(S,\overline{S})}{\vol(S)}\geq \frac{k(n-k)}{k(n-1)+2p+2q}\geq \frac{k\frac{n}{2}}{k(n-1+\frac{2p+2q}{k})}\geq \frac{n}{2(n-1+2p+2q)}>\frac{1}{2}-\ep,$$ whenever $n>(2p+2q-1)(\frac{1}{2\ep}-1)$.  This contradicts $h_G\le \frac{p}{q}=\frac{1}{2}-\ep$, so we must in fact have $k=0$ and hence $h_G(S)\ge \frac{p}{q}$, proving the result.
	\end{proof}

	\begin{lem}\label{lem:5/9}
		For every rational $\frac{p}{q}\in (\frac{1}{3},\frac{5}{9}]$ there exists a graph $G$ without isolated  vertices with $h_G=\frac{p}{q}$.
	\end{lem}
	\begin{proof}
		Let $G=G_{\ell,n}$ denote the graph obtained from $K_{3,n}$ by attaching $\ell$ leaves to each of the three vertices of high degree, visualized on Figure \ref{fig:hairybipartite}.

		\begin{figure}
			\centering
			\begin{tikzpicture}
				\definecolor{leafred}{RGB}{163,63,80}
				\definecolor{hubteal}{RGB}{35,91,98}
				\definecolor{edgegrey}{RGB}{148,148,148}
				\definecolor{vertexgrey}{RGB}{70,70,70}
				\tikzstyle{vertex}=[circle, draw=vertexgrey, fill=white, line width=0.6pt,
				inner sep=0pt, minimum size=5pt]
				\tikzstyle{redvertex}=[vertex, draw=leafred!75!black, fill=leafred]
				\tikzstyle{tealvertex}=[vertex, draw=hubteal!75!black, fill=hubteal]
				
				\coordinate (u1) at (1.4,1.57);
				\coordinate (u2) at (1.4,0);
				\coordinate (u3) at (1.4,-1.57);
				\coordinate (a1) at (0,1.90);
				\coordinate (b1) at (0,1.24);
				\coordinate (a2) at (0,0.33);
				\coordinate (b2) at (0,-0.33);
				\coordinate (a3) at (0,-1.24);
				\coordinate (b3) at (0,-1.90);
				\coordinate (w1) at (4.5,1.85);
				\coordinate (w2) at (4.5,1.11);
				\coordinate (w3) at (4.5,0.37);
				\coordinate (w4) at (4.5,-0.37);
				\coordinate (w5) at (4.5,-1.11);
				\coordinate (w6) at (4.5,-1.85);
				
				\foreach \i in {1,2,3} {
					\foreach \j in {1,2,3,4,5,6}
					\draw[edgegrey, line width=0.6pt] (u\i) -- (w\j);
					\draw[leafred, line width=1pt] (a\i) -- (u\i);
					\draw[leafred, line width=1pt] (b\i) -- (u\i);
				}
				
				\foreach \j in {1,2,3,4,5,6}
				\node[vertex] at (w\j) {};
				\foreach \i in {1,2,3} {
					\node[redvertex] at (a\i) {};
					\node[redvertex] at (b\i) {};
					\node[tealvertex] at (u\i) {};
				}
				
				\draw[decorate, decoration={brace, amplitude=4pt}, line width=0.5pt]
				(-0.25,1.12) -- (-0.25,2.02) node[midway, left=5pt] {$\ell$};
				\draw[decorate, decoration={brace, amplitude=4pt}, line width=0.5pt]
				(-0.25,-0.45) -- (-0.25,0.45) node[midway, left=5pt] {$\ell$};
				\draw[decorate, decoration={brace, amplitude=4pt}, line width=0.5pt]
				(-0.25,-2.02) -- (-0.25,-1.12) node[midway, left=5pt] {$\ell$};
				\draw[decorate, decoration={brace, amplitude=5pt}, line width=0.5pt]
				(4.75,1.97) -- (4.75,-1.97) node[midway, right=6pt] {$n$};
				
				\node[anchor=base] at (0,2.3) {leaves};
			\end{tikzpicture}
			\caption{$G_{\ell,n}$: a complete bipartite $K_{3,n}$ with additional $\ell$ leaves attached to each of the $3$ vertices on one side of the bipartition.}
			\label{fig:hairybipartite}
		\end{figure}
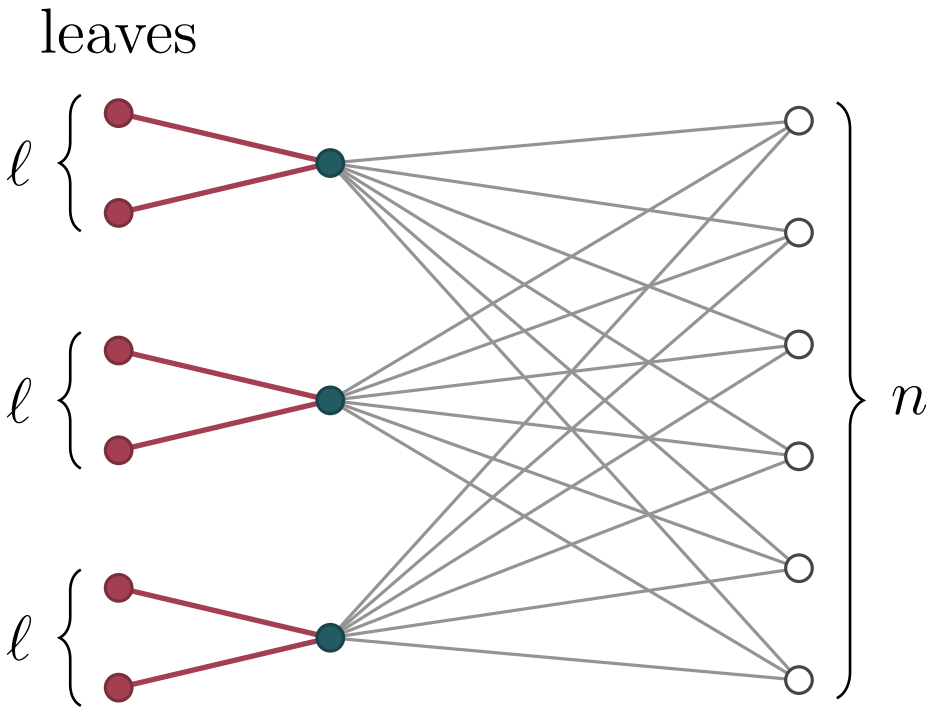

		\begin{claim} 
			If $n,\ell$ are multiples of $3$, and $\ell<n$, then $$h_{G_{\ell,n}}=\frac{5n+\ell}{9n+9\ell}.$$
		\end{claim}
		\begin{proof}
			Let $S\sub V(G)$ be a set with $h_G(S)=h_G$ and $\vol(S)\le \half \vol(G)$, and also let $T$ denote the part of size 3 in $K_{3,n}\sub G_{\ell,n}$.  We will analyze $h_G(S)$ based on the cardinality of $S\cap T$.  To this end, by applying \Cref{lem:condleaves} to both $S$ and $\overline{S}$, we observe that a leaf $u$ of $G_{\ell,n}$ is in $S$ if and only if its unique neighbor $v$ is also in $S$. 
			
			\textbf{Case 0:} If $|S\cap T|=0$ then $e(S)=0$ and hence $h_G(S)=1-\frac{2e(S)}{\vol(S)}=1$.
			
			\textbf{Case 1:} If $|S\cap T|=1$, then by our observation above, $S$ consists of this one vertex of $T$, all $\ell$ of its leaf vertices, and some $r\ge 0$ vertices from the part of size $n$ in $K_{3,n}$.  This means
			\[\ell+(\ell+n)+3r=\vol(S)\le e(G)=3\ell+3n,\]
			and rearranging yields
			$$r\leq \frac{\ell+2n}{3}.$$
			Note that
			$$e(S,\overline{S})=n-r+2r=n+r,$$ and hence  $$h_G(S)=\frac{e(S,\overline{S})}{\vol(S)}=\frac{n+r}{n+2\ell+3r}$$ which is minimised when $r$ is maximal due to $\ell<n$. Hence, after substituting the integer $r=\frac{\ell+2n}{3}$ for the optimal set of this case, we get $$h_G(S)\ge \frac{5n+\ell}{9n+9\ell}.$$   
			
			\textbf{Case 2:} If $|S\cap T|=2$, then again if $S$ contains $r$ vertices from the part of size $n$ we find
			$$\vol(S)=4\ell+2n+3r\leq 3\ell+3n=e(G),$$
			and hence $$r\leq \frac{n-\ell}{3}.$$
			We now have
			$$e(S,\overline{S})=2(n-r)+r=2n-r,$$
			so $$h_G(S)=\frac{e(S,\overline{S})}{\vol(S)}=\frac{2n-r}{2n+4\ell+3r}.$$ This is minimised when $r$ is maximal, giving $$h_G(S)\ge \frac{5n+\ell}{9n+9\ell}.$$ 
			
			\textbf{Case 3:} If $|S\cap T|=3$ and $\ell>0$, then
			\[\vol(S)\ge 3\ell +3(\ell+n)>3\ell+3n=e(G),\]
			a contradiction to our assumption $\vol(S)\le \half \vol(G)$, so this case can never occur.  If $\ell=0$ then by the same calculation above the only way to have $\vol(S)\le e(G)$ is if $S=T$, in which case we have $h_G(S)=1\geq \frac{5n+\ell}{9n+9\ell}$ since $e(S)=0$.
			
			In total we conclude that regardless of the choices of $S$ we have $h_G=h_G(S)\ge \frac{5n+\ell}{9n+9\ell}$.  Moreover, our analysis shows that taking e.g.\ $S$ to be 1 vertex from $T$ together with all of the leaves adjacent to this vertex and $\frac{\ell+2n}{3}$ vertices from the part of size $n$ (which is well-defined since $3|\ell,n$) yields a set $S$ with $\vol(S)\le \half\vol(G)$ and hence $h_G\le h_G(S)=\frac{5n+\ell}{9n+9\ell}$, proving the claim.
		\end{proof}
		Now for a given $\frac{p}{q}\in (\frac{1}{3},\frac{5}{9}]$, taking the graph $G=G_{\ell,n}$ with $n=27p-3q$ and $\ell=15q-27p$ (which are non-negative multiples of 3 satisfying $\ell<n$ since $\frac{p}{q}\in (\frac{1}{3},\frac{5}{9}]$) gives a graph with conductance $\frac{p}{q}$, proving the result.
	\end{proof}
	
	Combining Lemmas~\ref{lem:atmost1/2} and \ref{lem:5/9} establishes \Cref{above 5/9}(i) which we formally record for ease of reference.
	
	\begin{cor}\label{constructions}
		For every rational $\frac{p}{q}\in [0,\frac{5}{9}]$ there exists a graph $G$ without isolated vertices with $h_G=\frac{p}{q}$.
	\end{cor}

	\subsection{Proof of \Cref{above 5/9}(ii)}\label{section: above 5/9 part two}
	We show that there exist infinitely many conductances in $(\frac{5}{9},\frac{5}{9}+\ep)$ for any $\ep>0$ by considering $K_{3,n}$ for appropriate values of $n$.
	\begin{lemma}\label{lem:5/9dense}
		Let $n\equiv 1\pmod{3}$ be an integer. Then,
		\[
		h_{K_{3,n}}=\frac{5n-2}{9n-6}.
		\]
	\end{lemma}
	\begin{proof}
		For ease of notation let $G=K_{3,n}$ and let $T$ be its part of size 3.  Let $S\sub V(G)$ be such that $h_G=h_G(S)$ and $\vol(S)\le \half \vol(G)$.  We lower bound $h_G(S)$ based on the size of $S\cap T$.
		
		\textbf{Case 0:} If $|S\cap T|=0$ then $e(S)=0$ and hence $h_G(S)=1$.
		
		\textbf{Case 1:} If $|S\cap T|=1$ and if $S$ contains $r$ vertices from the part of size $n$ then $\vol(S)=n+3r$.  Since $\vol(S)\le \half \vol(G)=3n$, this implies $r\le \frac{2n}{3}$, which in turn means $r\le \frac{2n-2}{3}$ since $r$ is an integer and $n\equiv 1\mod 3$.  In total this yields
		\[
		h_G(S)
		=\frac{e(S,\bar S)}{\vol(S)}
		=\frac{n-r+2r}{n+3r}
		=\frac{n+r}{n+3r}
		\ge \frac{5n-2}{9n-6}.
		\]
		
		\textbf{Case 2:} If $|S\cap T|=2$ and if $S$ contains $r$ vertices from the part of size $n$ then $\vol(S)=2n+3r$.  This combined with $\vol(S)\le 3n$ implies $r\le \frac{n}{3}$ and hence $r\le \frac{n-1}{3}$, which yields
		\[
		h_G(S)
		=\frac{e(S,\bar S)}{\vol(S)}
		=\frac{2(n-r)+r}{2n+3r}
		=\frac{2n-r}{2n+3r}
		\ge \frac{5n+1}{9n-3}\ge \frac{5n-2}{9n-6}.
		\]
		
		\textbf{Case 3:} If $|S\cap T|=3$, then either $S$ contains no other vertices and $h_G(S)=1$, or 
		\[\vol(S)\ge 3n+1>\half \vol(G),\]
		a contradiction to the assumption we made on $S$.

		In all of these cases we conclude $h_G=h_G(S)\ge \frac{5n-2}{9n-6}$.  Moreover, the set $S$ consisting of 1 vertex from $T$ and $\frac{2n-2}{3}$ vertices from the part of size $n$ shows $h_G\le h_G(S)=\frac{5n-2}{9n-6}$, proving the result.
	\end{proof}
	
	Again we emphasize that Lemma~\ref{lem:5/9dense} gives an infinite family of graphs whose conductance
	value converges from above to $\frac{5}{9}$, proving
	Theorem~\ref{above 5/9}(ii).

	\section{Main Proofs}\label{sec:tools}
	We begin this section by establishing our key technical result \Cref{lem:probabilistic-extension} which gives good upper bounds on $h_G$ whenever $G$ contains a ``nice'' set of high-degree vertices.    We show that this result is enough to prove both \Cref{above 5/9}(iii) and \Cref{stability of K3n} unless $G$ is of a very specific structure which we handle using other techniques in \Cref{sec:large-maximum}.

	\subsection{Heavy-Light Partitions}
	As our stability result \Cref{stability of K3n} suggests, our bounds on the conductance will need to be particularly delicate for graphs which look like $K_{3,n}$.  To accomplish this, we will partition our vertex set based on vertices with large and small degrees.
	
	To this end, for any real number $\eta>0$ we define the $\eta$-partition of a graph $G$ to be the pair of sets $(H,L)$ defined by 
	\begin{equation}\label{eq: heavy-light-decomposition-def}
		H=\{v\in V(G):\deg(v)>\eta e(G)\},
		\qquad
		L=V(G)\setminus H.
	\end{equation}
	
	Ultimately, our proof strategy for showing $h_G\le \frac{5}{9}+\ep$ for all but finitely many non-star graphs will be to construct a set $S\sub V(G)$ with $h_G(S)\le \frac{5}{9}+\ep$ by having $S\cap H$ be chosen in a careful deterministic way and by having $S\cap L$ be chosen randomly.  This paradigm makes sense to consider for two reasons.  First, a heavy vertex can have a large effect on both volume and
	internal edges, so it should not be left to random fluctuations. By
	contrast, every light vertex has small degree, which means $\vol(S)$ and $e(S)$ will have small variance and hence be concentrated around their means.

	We collect a few facts about this partition which will be useful in what follows.
	
	\begin{lem}\label{lem:heavy-light}
		Let $G$ be a graph with $m$ edges, let $\eta>0$, and let $(H,L)$ be the $\eta$-partition of $G$.   
		\begin{itemize}
			\item[(i)] We have $|H|\le 2\eta^{-1}$ and $e(H)\le 2\eta^{-2}$.
			\item[(ii)] We have\[
			e(H,L)=m-e(H)-e(L),
			\]
			\[
			\vol(L)=m-e(H)+e(L),
			\]
			and, for every \(X\subseteq H\),
			\[
			\vol(X)\le e(X,L)+2e(H).
			\]
			\item[(iii)] We have $\sum_{u\in L} \deg(u)^2\le 2 \eta m^2$.
		\end{itemize}
	\end{lem}
	
	\begin{proof}
		For (i), since every vertex of \(H\) has degree greater than \(\eta m\),
		\[
		|H|\eta m
		\leq
		\sum_{v\in H}\deg (v)
		\le \sum_{v\in V(G)} \deg(v)=2m.
		\]
		Thus \(|H|\le2 \eta^{-1}\). Since \(G\) is simple it follows that
		\[
		e(H)\le\binom{|H|}{2}\le\frac2{\eta^2}.
		\]
		%
		For (ii), the three edge classes \(E(H)\), \(E(H,L)\), and \(E(L)\) partition
		\(E(G)\), so
		\[
		e(H,L)=m-e(H)-e(L).
		\]
		Consequently,
		\[
		\vol(L)
		=e(H,L)+2e(L)
		=m-e(H)+e(L).
		\]
		
		For \(X\subseteq H\), the contribution to \(\vol(X)\) from edges meeting
		\(L\) is \(e(X,L)\). All remaining contributions come from edges inside
		\(H\), each of which contributes at most two. Hence
		\[
		\vol(X)\le e(X,L)+2e(H).
		\]
		For (iii), every \(u\in L\) has \(\deg(u)\le\eta m\), and
		\[
		\sum_{u\in L}\deg (u)\le \sum_{u\in V(G)} \deg(u)=2m.
		\]
		Therefore
		\[
		\sum_{u\in L}\deg(u)^2
		\le
		\eta m\sum_{u\in L}\deg (u)
		\le2\eta m^2.
		\]
	\end{proof}
	
	We now state and prove the main technical result of this subsection.
	
	\begin{prop}[Probabilistic extension]\label{lem:probabilistic-extension}
		Let $G$ be a graph with $m$ edges, let $\eta>0$, and let $(H,L)$ be the $\eta$-partition of $G$.   Assume $\gamma,r>0$ are reals such that
		\begin{equation}\label{eq: assumptions on gamma and r}
			\frac{16}{m \eta^2} \le \gamma
			\quad \mbox{and} \quad
			\frac{8\eta}{\gamma^2}
			+
			\frac{2\eta}{r^2}
			<1.
		\end{equation}
		Let $X \subseteq H$ with $\vol(X)\leq m$. Then there exists \(Y\subseteq L\) such that, for \(S=X\cup Y\),
		\begin{align}
			\label{eq: extension has large inner density and small volume}
			\vol(S)\le m
			%
			\quad \mbox{and} \quad
			%
			e(S)\ge(p(1-p)-2\gamma-r)m,
		\end{align}
		where \[p:=\frac{m-e(X,L)}{m+e(L)}.\]
	\end{prop}
	In particular, this implies that whenever $S\ne \emptyset$ (which happens whenever $p(1-p)-2\gam -r>0$) that \[h_G\le h_G(S)=1-\frac{2e(S)}{\vol(S)}\le 1-2p(1-p)+4\gam +2r,\]
	and as such this yields good bounds whenever $p\approx \half$.

	\begin{proof} 
		The proof idea will be to choose $Y\sub L$ randomly by including each vertex in $Y$ independently and with probability close to $p$.  We will show that in expectation such a $Y$ has $S=X\cup Y$ satisfying our desired conditions, and then we will establish concentration results to show this happens with positive probability. In particular that means that there exists a $Y'\subset L$ with $S=X \cup Y'$ satisfying our condition.
		
		To set this up precisely, first observe that if $\gam\ge p$ then the lower bound on the RHS of \eqref{eq: extension has large inner density and small volume} becomes negative; that is,
		\[
		(p(1-p)-2\gamma - r)m \leq (p(1-p)-2p - r)m = -(p+p^2+r)m.  
		\]
		Thus using the assumption $\vol(X)\leq m$ we can take $Y=\varnothing, S=X$ and the proposition holds.  As such, from now on we may assume $\gam<p$.
		
		With this in mind, let $q:=p-\gamma>0$ and define $Y\sub L$ by including each vertex independently with probability $q$ and set $S=X\cup Y$.  We break up our remaining argument into an expectation and a concentration analysis of $S$.  For this we note the following easy to check identity:
		
		\begin{equation}\label{eq:internal-balance}
			p \, e(X,L)+p^2e(L)=mp(1-p).
		\end{equation}

		\medskip

		\noindent\textbf{Expectations.} 
		Every edge from \(X\) to \(L\) is an edge in \(S\) with probability
		\(q\), and every edge inside \(L\) is inside $S$ with probability \(q^2\).
		Therefore
		\[
		\E [e(S)]
		\ge q\, e(X,L)+q^2e(L).
		\]
		Using \eqref{eq:internal-balance} and \(q=p-\gamma\), we obtain
		\begin{align}
			\notag \E [e(S)]
			&\ge
			mp(1-p)
			-\gamma\bigl(e(X,L)+2p\,e(L)\bigr)
			+\gamma^2e(L)\\
			\label{eq:expected-I}&\geq 
			(p(1-p) -2\gamma)m
		\end{align}
		where the last inequality followed since $p\leq 1$ implies $e(X,L)+2p\,e(L) \leq \vol(L)\leq 2m$.  

		To bound $\E[\vol(S)]$, we use \Cref{lem:heavy-light}(ii) twice to find
		
		\begin{align*}
			\notag \E [\vol(S)]
			&=\vol(X)+\E[\vol(Y)] \\
			&=\vol(X)+(p-\gam)\vol(L)
			\\ &\le
			e(X,L)+2e(H)
			+(p-\gamma)\vol(L) \\
			\notag &=
			e(X,L)+2e(H)
			-\gamma\vol(L)+p\left(m-e(H)+e(L)\right) \\
			\notag &=
			e(X,L)+(2-p)e(H)
			-\gamma\vol(L)+p\left(m+e(L)\right)\\ 
			&\le e(X,L)+2e(H)
			-\gamma\vol(L)+p\left(m+e(L)\right)
		\end{align*}
		However, by definition of $p$, we have $p(m+e(L))=m - e(X,L)$ and thus we have 
		\begin{align}\label{eq: vol S best}
			\E [\vol(S)]
			&\le
			2e(H)
			-\gamma\vol(L)+m.
		\end{align}
		By Lemma~\ref{lem:heavy-light}(i), $e(H)\leq 2\eta^{-2}$, which combined with the hypothesis $\gamma \geq \frac{16}{m\eta^2}$ yields 
		\begin{equation}
			e(H)\leq \frac{\gamma m}{8} \label{eq:H bound}
		\end{equation}
		%
		and hence
		\[
		\vol(L)=m-e(H)+e(L)
		\ge m-e(H)
		\ge\left(1-\frac{\gamma}{8}\right)m
		\ge\frac{7m}{8},
		\]
		with the last step implicitly using $\gam<p\le 1$.
		Combining this with \eqref{eq: vol S best} and \eqref{eq:H bound} gives
		\begin{equation}\label{eq:expected-W}
			\E [\vol(S)]
			\le
			\left(1-\frac{5\gamma}{8}\right)m
			\le
			\left(1-\frac{\gamma}{2}\right)m.
		\end{equation}
		
		\medskip
		\noindent\textbf{Concentration.}  The random volume $\vol(S)$ is a constant plus the sum of weighted independent  Bernoulli random variables indexed by $u\in L$ which equal $\deg(u)$ with probability $q$ and 0 otherwise.  As such,
		
		\[\Var(\vol(S))=\sum_{u\in L} \deg(u)^2 q(1-q)\le 2\eta m^2,\]
		with this last inequality using $q(1-q)\le 1$ and \Cref{lem:heavy-light}(iii).  
		
		For $e(S)$, we observe that changing the choice of some $u\in L$ changes $e(S)$ by at most $\deg(u)$.  As such, the Efron--Stein bounded-difference estimate (see \cite{efron1981jackknife} for the original statement and \cite{efronsteinnonsymmetric1986} for the non-symmetric case which we use) gives
		\[
		\operatorname{Var}(e(S))\le \quart \sum_{u\in L} \deg(u)^2\le2\eta m^2.
		\]
		By \eqref{eq:expected-W} and Chebyshev's inequality,
		\[
		\Prob(\vol(S)>m)
		\le
		\frac{2\eta m^2}{(\gamma m/2)^2}
		=
		\frac{8\eta}{\gamma^2}.
		\]
		Similarly,
		\[
		\Prob(e(S)<\E [e(S)]-rm)
		\le
		\frac{2\eta m^2}{(rm)^2}
		=
		\frac{2\eta}{r^2}.
		\]
		The sum of these two probabilities is less than one by hypothesis. Hence there is a realization for which
		\[
		\vol(S)\le m
		\qquad\text{and}\qquad
		e(S)\ge\E [e(S)]-rm.
		\]
		Using \eqref{eq:expected-I}, this outcome satisfies
		\[
		e(S)\ge(p(1-p)-2\gamma-r)m,
		\]
		proving the result.
	\end{proof}
	
	As noted above, \Cref{lem:probabilistic-extension} yields good upper bounds on $h_G$ whenever $p\approx \half$, which unwinding the definitions means $e(X,L)\approx \half(m-e(L))$.  In the following two subsections, we show that such an $X$ can always be found provided appropriate hypotheses are made on $G$, with these hypotheses roughly saying $G$ does not contain vertices of too large a degree.

	\subsection{Proof of \Cref{above 5/9}(iii)}
	As mentioned at the start of the section, we will prove \Cref{above 5/9}(iii) except in one particular case which we mention below and handle in \Cref{sec:large-maximum}.
	
	Following our discussion in the previous subsection, we find a good $X\sub H$ in any graph $G$ which does not have a vertex of very large degree.
	
	\begin{lem}\label{lem:balanced-heavy}
		Let $G$ be a graph with $m$ edges, $\eta>0$, and $(H,L)$ the $\eta$-partition of $G$.  If $\Del(G)\le \half m$ and $2\eta^{-2} \le \half m$, then there exists some $X\sub H$ with
		\[
		\frac{m-2e(L)}3
		\le e(X,L) \le
		\frac{2m-e(L)}3.
		\]
	\end{lem}
	\begin{proof}
		For ease of notation let \[
		\ell=\frac{m-2e(L)}3,
		\qquad
		u=\frac{2m-e(L)}3.
		\]
		If \(e(L)\ge m/2\), then \(\ell\le0\), while \(u\ge m/3>0\).
		Thus \(X=\varnothing\) works.
		
		Suppose now that \(e(L)<m/2\). Then
		\[
		\ell>0,\qquad
		u>\frac m2.
		\]
		If there exists some $v\in H$ with $e(v,L)\ge \ell$, then $X=\{v\}$ satisfies \[\ell\le e(X,L)=e(v,L)\le \deg(v)\le  \half m<u,\]
		proving the result.
		
		We may thus assume $e(v,L)<\ell$ for all $v\in H$.  Let $X\sub H$ be a minimal subset of $H$ satisfying $e(X,L)\ge \ell$.  Such a (smallest) set $X$ exists since by \Cref{lem:heavy-light}(ii) and (i) we have
		\[e(H,L)=m-e(H)-e(L)=\ell+u-e(H)\ge \ell+u-2\eta^{-2}\ge \ell+u-\half m  \ge \ell.\]
		Since $\ell>0$ by hypothesis of $e(L)< \half m$, we have $X\ne \emptyset$.  Because $X$ is a minimal set with this property, we find for any $v\in X$ that
		\[\ell>e(X,L)-e(v,L)>e(X,L)-\ell,\]
		and hence $e(X,L)<2\ell\le u$ with this last step using $e(L)\ge 0$.  We conclude that this $X$ satisfies the desired conditions, giving the result.
	\end{proof}
	
	Combining this with \Cref{lem:probabilistic-extension} yields good conductance bounds on large graphs without very large maximum degrees.

	\begin{prop}\label{small max degree}
		Let \(0<\varepsilon<1/10\), and set
		$
		M_1(\varepsilon)= 1.6\cdot10^{17}\varepsilon^{-5}
		$.
		If \(G\) is a  graph on $m\geq M_1(\varepsilon)$ edges and $\Delta(G)\le\frac m2$ then
		
		\[
		h_G\le\frac59+\varepsilon.
		\]
	\end{prop}
	
	\newcommand{\heavy}{H}
	
	\begin{proof}
		
		Set 
		\[\eta=\frac{\ep^2}{10^7}, \qquad \gam=\frac{\ep}{100}, \qquad r=\frac{\ep}{4}.\]
		
		Let $(H,L)$ be the $\eta$-partition of $G$.  Note that \[m\ge M_1(\ep)\ge 4 (10^{14} \ep^{-4})\ep^{-1}=4\eta^{-2} \ep^{-1}.\] 
		In particular this means we can apply \Cref{lem:balanced-heavy} to find a set $X\sub H$ satisfying
		\begin{equation}\label{eq: eXL between}
			\frac{m-2e(L)}3
			\le e(X,L) \le
			\frac{2m-e(L)}3.
		\end{equation}
		This together with \Cref{lem:heavy-light}(ii) and (i) implies
		\begin{equation}\label{eq: X satisfies vol condition}
			\vol(X)\leq e(X,L)+2e(\heavy) 
			\leq \frac{2m-e(L)}{3}+ 4 \eta^{-2}\le \frac{2}{3}m+\ep m\le m.
		\end{equation}
		This, together with the observation
		\[
		\frac{8\eta}{\gamma^2}
		+
		\frac{2\eta}{r^2}
		=
		\frac{8}{1000}
		+
		\frac{32}{10^7}
		<1
		\]
		implies we can apply \Cref{lem:probabilistic-extension} with respect to $X$.  Recalling that $p=\frac{m-e(X,L)}{m+e(L)}$, we have by \eqref{eq: eXL between} that 
		\[p\leq \frac{m-\frac{m-2e(L)}{3}}{m+e(L)}=\frac{2m+2e(L)}{3(m+e(L))}=\frac{2}{3},
		\]
		and similarly 
		\[p\ge \frac{m-\frac{2m-e(L)}{3}}{m+e(L)}=\frac{m+e(L)}{3(m+e(L))}=\frac{1}{3}.\]
		Since $p(1-p)$ is concave, it follows that
		\[p(1-p)\ge \min\left\{
		\frac13\left(1-\frac13\right),
		\frac23\left(1-\frac23\right)
		\right\}
		=\frac29.\]
		As such, the set $S$ guaranteed by \Cref{lem:probabilistic-extension} has $\vol(S)\le m$ and
		\[
		e(S)
		\ge
		\left(
		\frac29-2\gamma-r
		\right)m=\left(
		\frac29-\frac{\ep}{50}-\frac{\varepsilon}{4}
		\right)m\ge \left(\frac{2}{9} -\frac{\ep}{2}\right)m>0.
		\]
		Again using that $\vol(S)\le m$, this all implies
		\[h_G\le h_G(S)=1-\frac{2 e(S)}{\vol(S)}\le 1-\frac{4}{9}+\ep,\]
		proving the result.
	\end{proof}
	\Cref{small max degree} is stated in terms of graphs with a large number of edges, and this in turn implies an analogous statement for a large number of vertices.
	
	\begin{cor}\label{small max degree vertex version}
		Let \(0<\varepsilon<1/10\), and set
		$
		M_2(\varepsilon)= 2\cdot 1.6\cdot10^{17}\varepsilon^{-5}
		$.
		If \(G\) is a finite graph without isolated vertices on $n\geq M_2(\varepsilon)$ vertices and $\Delta(G)\le\half e(G)$, then
		\[
		h_G\le\frac59+\varepsilon.
		\]
	\end{cor}
	\begin{proof}
		The graph not having isolated vertices implies $e(G)\ge \half n\ge M_1(\ep)$, so the result follows from \Cref{small max degree}
	\end{proof}
	
	With \Cref{small max degree vertex version} it remains only to consider graphs with $\Del(G)>\half e(G)$.  It turns out that such graphs have conductance substantially lower than $\frac{5}{9}$.
	
	\begin{lem}\label{very large degree}
		For every $\ep>0$ there exists $n_0$ such that if $G$ is an $n$-vertex graph without isolated vertices with $n\ge n_0$ and $\Del(G)>\half e(G)$, then $G$ is either a star or $h_G\le \frac{1}{2}+\ep$.
	\end{lem}
	
	The proof of \Cref{very large degree} requires a different approach than the methods of this section, so for ease of presentation we defer its proof until the next section and for now record how it implies \Cref{above 5/9}.

	\begin{proof}[Proof of \Cref{above 5/9}]
		Parts (i) and (ii) follow from \Cref{constructions} and \Cref{lem:5/9dense}.  For (iii), \Cref{small max degree vertex version} and \Cref{very large degree} combine to say that there are up to isomorphism only finitely many graphs without isolated vertices satisfying $h_G>\frac{5}{9}+\ep$ which are not stars (namely only those graphs $G$ with $v(G)$ smaller than either of the $n_0$'s from these lemmas).  Since the conductance of every star is 1, it follows that at most finitely many rationals in $(\frac{5}{9}+\ep,1]$ are realized as the conductance of a graph.
	\end{proof}
	
	\subsection{Proof of \Cref{stability of K3n}}
	Our strategy for proving \Cref{stability of K3n} follows the same framework as our proof of \Cref{above 5/9}(iii): we show that if $G$ is far from $K_{3,n-3}$ and is not of one particular form, then one can find a set $X\sub H$ with $e(X,L)\approx \half(m-e(L))$, and for a strong enough approximation this will imply $h_G\le \frac{5}{9}-\del$.  We begin by recording exactly how strong an approximation we need to obtain this desired conductance.
	
	\begin{lem}\label{claim.get nice h}
		Let \(0<\alpha\le1/6\) and set $\eta=\frac{\al^2}{10^7}$.
		Let \(G\) be a graph with 
		$ m\ge 1600\al^{-1}\eta^{-2}$ edges, and let $(H,L)$ be the $\eta$-partition of $G$. If there exists \(X\subseteq H\) such that
		\begin{equation}\label{eq: eXL between alpha}
			\frac{m-2e(L)}3+\alpha m
			\le e(X,L)\le
			\frac{2m-e(L)}3-\alpha m.
		\end{equation}
		Then
		\[
		h_G\le\frac59-\frac{\alpha}{10}.
		\]
	\end{lem}
	That is, a linear improvement to the bound from \Cref{lem:balanced-heavy} implies a constant improvement to the corresponding conductance bound.
	\begin{proof}
		The details of the argument are very similar to that of \Cref{small max degree}, and as such we will be somewhat terse in our exposition. 
		
		Let $\gam=r=\frac{\al}{100}$, noting that
		\begin{align}
			\frac{8\eta}{\gamma^{2}}+\frac{2\eta}{r^{2}}=\frac{8}{10^{3} }+\frac{2 }{10^{3}}=\frac{1}{10^{2}}<1,
		\end{align}
		and also for $m\ge 1600 \al^{-1} \eta^{-2}$ that
		\[\frac{16}{m \eta^2}\le \frac{\al}{100}=\gam.\]
		Also observe that
		\[\vol(X)\le e(X,L)+2e(H)\le \frac{2m-e(L)}{3}-\al m+4\eta^{-2}\le \frac{2}{3}m\le m.\]
		It follows that we can apply \Cref{lem:probabilistic-extension}  with respect to $X$.  Recalling $p=\frac{m-e(X,L)}{m+e(L)}$ and letting $\be:=\frac{\al m}{m+e(L)}$, we find from the hypothesis on $e(X,L)$ that
		\[\frac{1}{3}+\be\le p\le \frac{2}{3}-\be\]
		Because $p(1-p)$ is concave we have
		\begin{equation*}
			p(1-p)\geq 
			(\tfrac{1}{3}+\beta)(\tfrac{2}{3}-\beta) = \tfrac{2}{9}+\tfrac{1}{3}\beta - \beta^2.
		\end{equation*}
		Also note by definition that $\half \al \le \be \le \al\le \frac{1}{6}$, with the upper bound $\be\le \frac{1}{6}$ implying the function $\frac{1}{3}\beta-\beta^2$ is minimized when $\beta$ is as small as possible, and hence
		\[p(1-p)\ge \frac{2}{9}+\frac{1}{3}\beta-\beta^2 \ge \frac{2}{9}+\frac{\al}{6}-\frac{\al^2}{4}\ge \frac{2}{9}+\frac{\alpha}{8}.\]
		
		Letting $S$ be the set guaranteed by \Cref{lem:probabilistic-extension}, we have \(\vol(S)\le m\) and by the above that
		\[
		\begin{aligned}
			e(S)
			&\ge(p(1-p)- 2\gamma-r)m\\
			&\ge
			\left(
			\frac29+\frac{\alpha}{8}
			-\frac{2\alpha}{100}-\frac{\alpha}{100}
			\right)m\\
			&=
			\left(\frac29+\frac{19 \alpha}{200}\right)m.
		\end{aligned}
		\]
		It follows that\[
		h_G
		\le h_G(S)=1-\frac{2e(S)}{\vol(S)}\le 
		1-2\left(\frac{2}{9}+\frac{19\alpha}{200}\right)
		=
		\frac59-\frac{19\alpha}{100}
		\le
		\frac59-\frac{\alpha}{10}.
		\]
	\end{proof}

	Similar to our analysis in \Cref{lem:balanced-heavy}, we will be able to find an $X$ as in \Cref{claim.get nice h} unless $G$ is of a very particular form which implies it has conductance not much larger than $\half$.  The particular form we consider is the following.
	
	\begin{prop}\label{stability annoying tree case}
		For all $\varepsilon>0$ there exists $\be>0$ sufficiently small and $n_0$ sufficiently large such that the following holds: if $G$ is an $n$-vertex graph without isolated vertices with $n\ge n_0$ and which has a vertex $v$ such that $e(G-v)\le (1+\be)n$ and $\Del(G-v)\le \be n$, then either $G$ is a star or $h_G\le \half+\varepsilon$.
	\end{prop}
	
	Again we defer the proof of this to the following section and use this to prove our main theorem for the subsection.  We begin by proving a weak stability theorem.  Here we write $\Del_r(G)$ to denote the $r$th largest degree of $G$, so for example $\Del_1(G)=\Del(G)$; and when $G$ is clear from context we simply write $\Del_r$.
	\begin{prop}\label{stability third largest degree is large}
		For all $\ep>0$ there exists some $\del=\del(\ep)>0$ and $m_0=m_0(\ep)>0$ such that if $G$ is a graph without isolated vertices which is not a star with $e(G)=m\ge m_0$ and $\Del_3(G)\le (\frac{1}{3}-\ep)e(G)$, then $h_G\le \frac{5}{9}-\del$.
	\end{prop}
	\begin{proof}
		If $\Del_1(G)>\half e(G)$ then the result follows from \Cref{very large degree} since the present hypothesis of $e(G)\ge m_0$ implies $v(G)\ge \sqrt{e(G)}\ge \sqrt{m_0}$, so we may assume from now on that $\Del_1(G)\le \half e(G)$.  Our goal will be to find a set $X\sub \heavy$ as in  \Cref{claim.get nice h} with respect to $\al=\min\{\ep/6,\al_0\}$ where $\al_0$ is some sufficiently small absolute constant, from which we will conclude the result with $\del=\min\{\frac{\al}{10},.01\}$.
		
		To this end, let $\eta=\frac{\al^2}{10^7}$, noting that for $m_0$ sufficiently large we have $m\ge 1600\al^{-1} \eta^{-2}$, and let $(H,L)$ be the $\eta$-partition of $G$.  For convenience, we order the vertices of $H$ as $v_1,v_2,\ldots$ such that $e(v_1,L)\ge e(v_2,L) \ge \cdots$ and we let \[d_i:=e(v_i,L).\]   We now break our argument for finding $X$ into three main cases.  For this we will frequently use without comment the fact that if we find $X\sub H$ with 
		\[\frac{m-2e(L)}{3}+\al m \le e(X,L)\le \frac{2m-e(L)}{3}-\al m\]
		then \Cref{claim.get nice h} gives the desired conductance bound.  We will also without comment make use of the inequality \[\al m \ge  2\eta^{-2}\ge e(H)\]
		with the second inequality using \Cref{lem:heavy-light}(i), as well as the formula \[\sum_i d_i=e(H,L)=m-e(L)-e(H).\]
		
		\textbf{Case 1: we have\[\frac{m-2e(L)}{3}+\al m \le 0.\]} take $X=\emptyset$ and observe that 
		\[\frac{m-2e(L)}{3}+\al m \le 0= e(X,L)\le \frac{2m-e(L)}{3}-\al m,\]
		with this last step holding for $\al\le 1/3$.
		
		\textbf{Case 2: the previous case does not hold and}
		
		\[ \Delta_{1}\le \frac{2m-e(L)}{3}-\alpha m.\]
		
		The fact that the previous case does not hold in particular implies for $\al<1/3$ that $e(L)<m$ and hence $H\ne \emptyset$.  As $d_{1}\leq \Delta_{1}\leq \frac{2m-e(L)}{3}-\alpha m$, if $d_{1}\geq \frac{m-2e(L)}{3}+\alpha m$  then taking $X=\{v_{1}\}$ will satisfy the desired condition.  As such we may assume $d_{1}<\frac{m-2e(L)}{3}+\alpha m$, which means 
		$$
		\sum_{i\geq 2}d_{i} =\frac{2m-e(L)}{3}-\al m+\frac{m-2e(L)}{3}+\alpha m -e(H) -d_{1}\geq
		\frac{2m-e(L)}{3}-\alpha m-e(H)\geq \frac{m-2e(L)}{3}+\alpha m,
		$$
		with the last inequality using $m/3\ge 3\al m$ for $\al\le 1/9$.  As such, there exists a smallest integer $k\geq 2$ such that 
		\begin{align}
			\sum_{i=2}^{k}d_{i}\geq \frac{m-2e(L)}{3}+\alpha m.
		\end{align}
		
		Since $d_{2}\leq d_{1} < \frac{m-2e(L)}{3}+\alpha m$, it holds that $k\geq 3$. Setting $X=\{v_{2}, \dots, v_k \}$,  by the minimality of $k$ and the condition on $\Delta_{3}$:
		\begin{align*}
			\frac{m-2e(L)}{3}+\alpha m\leq e(X,L) &< \frac{m-2e(L)}{3}+\alpha m +d_{k}\\ 
			&\leq \frac{m-2e(L)}{3}+\alpha m +\Del_3\\
			&\leq \frac{m-2e(L)}{3}+\alpha m+\left(\frac{1}{3}-\varepsilon \right)m\\
			&= \frac{2m-e(L)}{3}-\alpha m - \left( \frac{e(L)}{3}+(\varepsilon-2\alpha)m \right)\\&
			\leq \frac{2m-e(L)}{3}-\alpha m,
		\end{align*}
		with the last inequality using $\al\le \ep/6$.  We conclude that $X$ satisfies the desired conditions in this case.
		
		\textbf{Case 3: none of the previous occur; that is,}
		
		\begin{equation}\label{eq:case3}
			\frac{m-2e(L)}{3}+\alpha m> 0,\qquad \frac{2m-e(L)}{3}-\alpha m < \Delta_{1}.
		\end{equation}
		
		We begin by making some strong structural observations about the particular case we are in.
		\begin{claim}
			In this case we have
			\[\left(\half-3\al\right)m\le e(L)\le \left(\half +\frac{3}{2}\al \right)m,\]
			\[\Del_1\ge \left(\half-\frac{3}{2}\al\right)m,\]
			\[\Del_2\le 5\al m.\]
		\end{claim}
		\begin{proof}
			Rearranging the first inequality of \eqref{eq:case3} yields the stated upper bound for $e(L)$, and this upper bound for $e(L)$ together with the second inequality of \eqref{eq:case3} yields the stated lower bound for $\Del_1$.
			
			To lower bound $e(L)$, we rearrange the second inequality of \eqref{eq:case3} and use the hypothesis $\Del_1\le \frac{m}{2}$ to obtain
			\[e(L)>2m-3\Del_1-3\al m\ge \left(\half-3\al\right)m.\]
			
			For $\Del_2$, the bound is immediate if $\Del_2\le \eta m$ because $\eta \le 5\al$.  As such we may assume $\Del_2>\eta m$, which by definition means the vertex $v$ of degree $\Del_2$ lies in $H$.  But observe that
			\[\Del_2=\deg(v)\le m-(\Del_1-1)-e(L)\]
			with the inequality using that $v$ is not incident to any of the edges of $G[L]$ and is incident to at most one edge incident to the vertex of degree $\Del_1$.  This inequality together with our lower bounds for $\Del_1$ and $e(L)$ imply
			\[\Del_2\le 1+4.5\al m\le 5\al m.\]
		\end{proof}
		This lower bound on $\Del_1$ implies for $\al$ sufficiently small that $H\ne \emptyset$, and in particular the vertex $v$ of degree $\Del_1$ lies in $H$.  We note for later that the same argument we used above to show $\Del_2\le 5\al m$ more generally implies
		\[e(G-v)-e(L)\le m-(\Del_1-e(H))-e(L)\le 5\al m.\]
		
		The lower bound for $\Del_1$ and upper bound for $e(L)$ imply
		\[n\ge \deg(v)\ge \left(\half-\frac{3}{2}\al\right)m=\frac{1-3\al }{1+3\al }\left(\half+\frac{3}{2}\al \right)m\ge \frac{1-3\al }{1+3\al } e(L),\]
		and this in turn means
		\[e(L)\le \frac{1+3\al}{1-3\al} n=\left(1+\frac{6\al }{1-3\al}\right)n\le (1+10\al)n.\]
		By using this together with a rearrangement of our lower bound for $e(L)$ we find
		\[m\le \frac{2}{1-6\al} e(L)\le 4 e(L)\le (4+40\al )n\le 5n.\]
		Combining all these facts, we find that
		\[\Del(G-v)\le \Del_2(G)\le 5\al m\le 25 \al n,\]
		and 
		\[e(G-v)=e(L)+(e(G-v)-e(L))\le (1+10\al)n+5\al m\le (1+35\al)n.\]
		
		It follows that for $\al$ sufficiently small we can apply \Cref{stability annoying tree case} to get $h_G\le .54$ since $G$ is not a star and $m\geq m_0$ gives $n\geq n_0$, proving the result with respect to our choice $\del=\min\{\frac{\al}{10},.01\}$.  
	\end{proof}

	We now prove our main stability result.
	\begin{proof}[Proof of \Cref{stability of K3n}]
		Recall that we wish to prove for all $\ep>0$ that there exists some $\del,n_0>0$ such that if $G$ is an $n$-vertex graph without isolated vertices which has $n\ge n_0$ and is at edit distance greater than $\ep n$ from $K_{3,n-3}$, then either $h_G\le \frac{5}{9}-\del$ or $G$ is a star.
		
		It suffices to prove this for $\ep$ sufficiently small and we implicitly use throughout that $\ep$ is sufficiently small; conditioned on this we further assume that $n$ is sufficiently large in terms of $\ep$ which in turn implies $e(G)$ is sufficiently large due to $G$ having no isolated vertices.  Let $\del'=\del(\ep^2)$ be the constant from \Cref{stability third largest degree is large} with respect to $\ep^2$.  We aim to show the theorem holds with $\del=\min\{\del',\frac{\ep}{100}\}$.  With these parameters in mind, fix an $n$-vertex graph $G$ without isolated vertices which is not a star and which is at edit distance greater than $\ep n$ from $K_{3,n-3}$.
		
		Let $v_1,v_2,v_3$ be the three highest degree vertices of $G$.  By \Cref{stability third largest degree is large} applied to $\ep^2$ with respect to $n$ and hence $e(G)\ge n/2$ sufficiently large, we have that if $\deg(v_i)< (1/3-\ep^2) e(G)$ for some $i$ then $h_G\le \frac{5}{9}-\del'\le \frac{5}{9}-\del$ and we are done, so we may assume 
		\begin{equation}
			\deg(v_i)\ge \left(\frac{1}{3}-\ep^2\right)e(G)\ \ \ \  \forall\  1\le i\le 3. \label{eq:degree vi is large}
		\end{equation}  
		Note that this implies
		\begin{equation}(1-3\ep^2)e(G)\le \deg(v_1)+\deg(v_2)+\deg(v_3)\le 3n,\label{eq:claim vi estimate}\end{equation}
		and hence
		\begin{equation} e(G)\le \frac{3}{1-3\ep^2} n\le 3.1n. \label{eq: G has few edges}\end{equation}
		Similarly \eqref{eq:degree vi is large} implies for all $i$ that
		\[\left(\frac{2}{3}-2\ep^2 \right)e(G)+\deg(v_i)\le \deg(v_1)+\deg(v_2)+\deg(v_3)\le e(G)+3,\]
		since the sum of degrees counts every edge of $G$ at most once except for the at most 3 edges between these $v_i$ vertices, and using this with \eqref{eq: G has few edges} gives
		\begin{equation}\deg(v_i)\le \left(\frac{1}{3}+2\varepsilon^{2}\right)e(G)+3\le \frac{1}{3}e(G)+7\ep^2 n  \ \ \ \  \forall\  1\le i\le 3,\label{eq:degree vi not too large}\end{equation}
		provided $n$ is sufficiently large in terms of $\ep$.  These facts combine to give the following structural observation.
		
		\begin{claim}\label{claim that G' is close to G}
			Let $G'\sub G$ be the spanning subgraph consisting of all edges of $G$ which are between a vertex in $\{v_1,v_2,v_3\}$ and a vertex in $V(G)\sm \{v_1,v_2,v_3\}$.  Then $e(G')\ge e(G)-10\ep^2 n$. 
		\end{claim}
		\begin{proof}
			We have
			\[\deg_G(v_1)+\deg_G(v_2)+\deg_G(v_3)\le e(G')+6,\]
			since this degree sum counts every edge of $G'$ at most once plus the up to three edges within $\{v_1,v_2,v_3\}$ in $G$ twice.  Combining this with the first inequality of \eqref{eq:claim vi estimate} and \eqref{eq: G has few edges} gives
			\[e(G')\ge (1-3\ep^2)e(G)-6\ge e(G)-9.3\ep^2 n-6\ge e(G)-10 \ep^2 n,\]
			with this holding for $\ep$ sufficiently small and $n$ sufficiently large.
			
		\end{proof}
		Observe that if $e(G')\ge 3n-\ep n/2$ then $G$ would be within edit distance $\ep n$ of $K_{3,n-3}$ since the claim implies we can delete at most $10\ep^2 n\le \ep n/2$ edges from $G$ to obtain a subgraph of $K_{3,n-3}$ which is missing at most $\ep n/2$ edges.  As such, the hypothesis of the theorem implies \begin{equation}e(G')<3n-\ep n/2.\label{eq: G' has few edges}\end{equation} 
		
		We aim to show $h_G$ is small by using a set $S$ of the form $\{v_i\}\cup N_i$ with $N_i\sub N_{G'}(v_i)$.  For this, we note that if any such set $S$ satisfies $\vol(S)\le e(G)$ then 
		\[h_G(S)=1-\frac{2e(S)}{\vol(S)}\le 1-\frac{2|N_i|}{e(G)},\]
		with this inequality using $\vol(S)\le e(G)$ and that $e(S)\ge |N_i|$ since each $N_i$ vertex is a neighbor of $v_i$.  As such, our goal will be to find some $v_i$ and large set of neighbors $N_i$ satisfying $\vol(S)\le e(G)$, which is equivalent to having $\vol(N_i)\le e(G)-\deg(v_i)$.
		
		Let $D_j$ denote the set of vertices of $V(G')\sm \{v_1,v_2,v_3\}$ which have degree $j$ in $G'$.  Let $a_i^j=|N_{G'}(v_i)\cap D_j|$ and define $s_i=2a_i^1+a_i^2$, which intuitively measures how much ``savings'' in volume we have compared to $K_{3,n-3}$ for any $N_i$ which includes all vertices counted by $a_i^1$ and $a_i^2$. 
		
		\begin{claim}
			There exists some $i$ with $s_i\ge \frac{\ep}{30}e(G)$ 
		\end{claim}
		\begin{proof}
			Observe by definition that
			\[s_1+s_2+s_3=2|D_1|+2|D_2|,\]
			since each vertex $u\in D_2$ is counted twice in the sum $a_1^2+a_2^2+a_3^2$ due to it having two $v_i$ neighbors.  Also observe by definition that $\sum_{j=0}^3 |D_j|=n-3$ and $e(G')=\sum_{j=0}^3 j|D_j|$, and  combining these equalities gives 
			\[3|D_0|+2|D_1|+|D_2|= 3n-9-e(G').\]
			Lastly, because each vertex in $D_0$ is isolated in $G'$ but not isolated in $G$ by hypothesis, we have $|D_0|\le  2(e(G)-e(G'))\le 20\ep^2 n$ by \Cref{claim that G' is close to G}.  Putting all this together with \eqref{eq: G' has few edges} and \eqref{eq: G has few edges} gives
			\begin{align*}
				s_1+s_2+s_3\ge 2|D_1|+|D_2|=3n-9-e(G')-3|D_0|\ge \ep n/2-9-60\ep^2 n\ge \frac{\ep}{2.5} n\ge  \frac{\ep}{10} e(G),
			\end{align*}
			and the pigeonhole principle then gives the result for some choice of $i$.
		\end{proof}
		We fix an $i$ as in this claim from now on.  Let $\mathcal{L}=N_{G'}(v_i)\cap (D_1\cup D_2)$ and $\mathcal{H}=N_{G'}(v_i)\cap D_3$; here we use the notation $\mathcal{L},\mathcal{H}$ to stand for low and high degrees in order to not conflict with our previous usage of $L,H$ for our heavy-light partitions.  We break our argument into several cases.
		
		\textbf{Case 1: $\vol(\mathcal{L})>e(G)-\deg(v_i)-20\ep^2 n$}.  Our goal in this case will be to pick some $N_i\sub \mathcal{L}$.  We note that because each vertex in $\mathcal{L}$ has at most two neighbors in $G'$ and since there are at most $10\ep^2 n$ edges in $G-G'$, any such choice of $N_i$ will satisfy
		\[\vol(N_i)\le 2|N_i|+20\ep^2 n.\]
		
		First consider the subcase that $\vol(\mathcal{L})\le e(G)-\deg(v_i)$.  Taking $N_i=\mathcal{L}$ and $S=\{v_i\}\cup N_i$ by definition satisfies $\vol(S)\le e(G)$, which together with the inequality above and the case we are in implies
		\[h_G\le h_G(S)\le 1-\frac{2|N_i|}{e(G)}\le 1-\frac{e(G)-\deg(v_i)-40\ep^2 n}{e(G)},\]
		and using the observation $\deg(v_i)\le \frac{1}{3} e(G)+7\ep^2 n$ from \eqref{eq:degree vi not too large} together with $e(G)\ge n/2$ from having no isolated vertices gives
		\[h_G\le \frac{1}{3}+\frac{47\ep^2 n}{n/2}\le \frac{1}{3}+100 \ep^2,\]
		and for $\ep$ sufficiently small this is smaller than $5/9-\del$.
		
		Now consider the subcase $\vol(\mathcal{L})>e(G)-\deg(v_i)$
		Let $N_i\sub \mathcal{L}$ be a maximal set such that $\vol(N_i)\le e(G)-\deg(v_i)$, noting that by hypothesis of this case there must exist some $x\in \mathcal{L}\sm N_i$.  The fact that $N_i$ is maximal with respect to this property and $x\notin N_i$ implies \[\vol(N_i)\ge e(G)-\deg(v_i)-\deg(x)\ge e(G)-\deg(v_i)-10\ep^2 n-2\ge e(G)-\deg(v_i)-20\ep^2 n,\]
		where this second inequality used that $x\in \mathcal{L}$ has at most 2 neighbors in $G'$ and at most $10\ep^2 n$ neighbors in $G-G'$ by \Cref{claim that G' is close to G}.
		Again using $\vol(N_i)\le 2|N_i|+20\ep^2 n$ and $\deg(v_i)\le \frac{1}{3}e(G)+7\ep^2 n$ gives
		\[|N_i|\ge \half (e(G)-\deg(v_i)-40 \ep^2 n)\ge \frac{1}{3}e(G)-30\ep^2 n.\]
		Letting $S=\{v_i\}\cup N_i$, we have by construction of $N_i$ that $\vol(S)=\deg(v_i)+\vol(N_i)\le e(G)$, and hence
		\[h_G\le h_G(S)\le 1-\frac{2|N_i|}{e(G)}\le \frac{1}{3}+\frac{60 \ep^2 n}{e(G)}\le \frac{1}{3}+120 \ep^2,\]
		with this last step using $e(G)\ge n/2$ due to $G$ having no isolated vertices.  For $\ep$ sufficiently small this is smaller than $5/9-\del$, giving the result.
		
		\textbf{Case 2: $\vol(\mathcal{L})+3|\mathcal{H}|\le e(G)-\deg(v_i)-20\ep^2 n$}.  Take $N_i=N_{G'}(v_i)=\mathcal{L}\cup \mathcal{H}$.  Similar to our analysis in the previous case we observe \[\vol(N_i)=\vol(\mathcal{L})+\vol(\mathcal{H})\le \vol(\mathcal{L})+3|\mathcal{H}|+20\ep^2 n\le e(G)-\deg(v_i),\]
		with this last inequality using the case we are in.
		We also observe \[|N_i|\ge \deg(v_i)-2\ge \frac{1}{3}e(G)-\ep^2 e(G)-2 \ge \frac{1}{3}e(G)-5\ep^2 n,\] with the second step using \eqref{eq:degree vi is large} and the third using \eqref{eq: G has few edges}.  Using this and the exact same analysis as in the previous case for $S=\{v_i\}\cup N_i$ gives the result.
		
		\textbf{Case 3: Neither of the previous two cases apply}. Define \[t:=\left\lfloor\frac{e(G)-\deg(v_i)-20\ep^2 n-\vol(\mathcal{L})}{3}\right\rfloor,\] noting by assumption of us not being in the first case that $t\ge 0$, and not being in the second case implies $t\le |\mathcal{H}|$.  Let $N_i$ consist of all of $\mathcal{L}$ together with a set of $t$ vertices of $\mathcal{H}$, which is well defined since $t\le |\mathcal{H}|$, and observe that
		\[\vol(N_i)\le \vol(\mathcal{L})+3t+20\ep^2 n\le e(G)-\deg(v_i),\]
		with the last inequality using the definition of $t$.
		To bound the size of $N_i$, we note that
		\[\vol(\mathcal{L})\le |N_{G'}(v_i)\cap D_1|+2|N_{G'}(v_i)\cap D_2|+20\ep^2 n=a_i^1+2a_i^2+20\ep^2 n=3|\mathcal{L}|-s_i+20\ep^2n,\]
		where this last equality used $|\mathcal{L}|=a_i^1+a_i^2$ and $s_i=2a_i^1+a_i^2$.
		From this and the definition of $t$ it follows that
		\[3|N_i|=3|\mathcal{L}|+3t\ge \vol(\mathcal{L})+s_i-20\ep^2 n+3t\ge e(G)-\deg(v_i)-3+s_i-40\ep^2 n\ge \left(\frac{2}{3}+\frac{\ep}{30}\right)e(G)-48\ep^2 n,\]
		with this last step using \eqref{eq:degree vi not too large} and that $s_i\ge \frac{\ep}{30}e(G)$ by construction.  It follows then that the set $S=\{v_i\}\cup N_i$ satisfies
		\[h_G\le h_G(S)\le 1-\frac{2|N_i|}{e(G)}\le \frac{5}{9}-\frac{2}{90}\ep+\frac{32\ep^2 n}{e(G)}\le \frac{5}{9}-\frac{2}{90}\ep+64\ep^2\le \frac{5}{9}-\frac{\ep}{100}\le \frac{5}{9}-\del,\]
		proving the result.
	\end{proof}
	
	\section{Graphs with Nearly Dominating Vertices}\label{sec:large-maximum}
	
	In the previous section, we derived our main result conditional on the assumption that Lemma~\ref{very large degree} and Proposition~\ref{stability annoying tree case} hold. Solving that requires us to deal with graphs $G$ which roughly have the structure of having a nearly dominating vertex $v$ such that $G-v$ is sparse. To analyze such graphs we establish a partition lemma for trees.
	
	
	In what follows, the tree $T$ should be thought of as a spanning tree of the non trivial component of $G-v$ and the function $w:V(T)\to \R$ as being defined by $w(u)=\deg_{G-v}(u)$.  For any function $w:V(T)\to \R$ and a subset or subtree $S$ of $T$ we define $w(S)=\sum_{u\in S} w(u)$, which in the case of $w(u)=\deg_{G-v}(u)$ reduces to $w(S)=\vol_{G-v}{(S)}$.

	\begin{lem}\label{tree partition lemma}
		Let $C,\Del\ge 1$ be real numbers, $T$ a tree with maximum degree at most $\Del$, and $w:V(T)\to [1,\Del]$.   If $w(T)\ge 2C$, then one can partition $V(T)$ into subtrees $T'_1,\ldots,T'_t$ such that $C\le w(T'_i)\le 3 C\Del$ for all $i$.
	\end{lem}
	\begin{proof}
		Suppose that the hypotheses of the lemma hold. We begin by constructing a slightly different partition. 
		
		\begin{claim}
			There exists a partition of $V(T)$ into subtrees $T''_1,\ldots,T''_t,R$ with $t\ge 1$ such that $C\le w(T''_i)\le 2C\Del$ for all $i$ and such that $w(R)< C$.
		\end{claim}    \begin{proof}
			Arbitrarily root $T$ at a vertex $r$.   For each vertex $u\in V(T)$, let $T_u$ denote the subtree rooted at $u$; that is, this is the subtree consisting of $u$ and all of its descendants. 
			
			Choose  $u_1$ be a vertex of $T$ which is farthest from $r$ among veertices $u$ satisfying $w(T_u)\ge C$; such a (farthest) vertex $u_1$ must exist since $w(T_r)=w(T)\ge 2C\ge C$.  By definition of $u_1$, each of its at most $\Del$ children $v$ satisfies $w(T_v)<C$, so in total
			\[C\le w(T_{u_1})\le w(u_1)+C\Del \le \Del+ C\Del\le 2C \Del .\]
			Take $T''_1=T_{u_1}$ and remove $T_{u_1}$ from $T$ to get a new tree $T_1=T-T_{u_1}$.  We iteratively repeat this procedure as long as our remaining tree $T_i$ satisfies $w(T_i)\ge C$, and when eventually $w(T_i)<C$ we take $R=T_i$ and conclude the result.
		\end{proof}
		If the $R$ subtree from the claim is empty then taking $T'_i=T''_i$ for all $i$ gives the partition for Lemma~\ref{tree partition lemma}.  If $R$ is non-empty then there must exist an edge from $R$ to some $T''_i$.  We then define $T'_i=T''_i\cup R$ and observe that $C\le w(T'_i)\le 2C\Del+C\le 3C\Del$.  Taking $T'_j=T''_j$ for all other $j$ then gives the desired partition.
	\end{proof}
	
	The following basic observation will also be useful.
	
	\begin{lem}\label{unique connected component}
		Let $G$ be a graph without isolated vertices.  If $G$ is not a star and if $h_G>\half$ then for every $v\in V(G)$, the graph $G-v$ contains a unique non-trivial connected component $H$, and moreover this component satisfies $\vol(V(H))>\half \vol(G)$.
	\end{lem}
	\begin{proof}
		If $G$ is not a star and has no isolated vertices then $G-v$ must contain at least one non-trivial connected component $H$.  If $\vol(V(H))\le \half \vol(G)$ then taking $S=V(H)$ gives
		\[h_G\le h_G(S)=\frac{|N(v)\cap S|}{|N(v)\cap S|+2e(S)}\le \frac{|S|}{|S|+2(|S|-1)}\le \half,\]
		where this second to last inequality used that $G[S]$ is connected and the last inequality used $|S|\ge 2$ since $H$ is non-trivial.  This contradicts $h_G>\half$, so every non-trivial connected component must have $\vol(V(H))>\half \vol(G)$, and this is only possible if there is exactly one such component.
	\end{proof}
	
	We can combine these results to show $h_G\le \half+o(1)$ whenever $G-v$ has at most $(1+o(1))n$ edges and maximum degree $o(n)$. Let us recall Proposition~\ref{stability annoying tree case} before proving it.
	
	\begin{recalledprop}
		For all $\ep>0$ there exists $\be>0$ sufficiently small and $n_0$ sufficiently large such that the following holds: if $G$ is an $n$-vertex graph without isolated vertices with $n\ge n_0$ and which has a vertex $v$ such that $e(G-v)\le (1+\be)n$ and $\Del(G-v)\le \be n$, then either $G$ is a star or $h_G\le \half+\ep$.
	\end{recalledprop}
	\begin{proof}[Proof of \Cref{stability annoying tree case}]
		
		Let $G$ be as in the hypothesis with $\be$ sufficiently small and $n_0$ sufficiently large as a function of $\ep$ so that the following argument goes through. We will also need a sufficiently large constant $C$ for our argument. Throughout we assume $C$ is picked first to be sufficiently large, then $\beta$ picked to be sufficiently small in terms of $C$, and finally $n_0$ (and hence $n$) picked to be sufficiently large in terms of $C$ and $\beta$. By \Cref{unique connected component} we may assume $G-v$ has exactly one non-trivial connected component $H$, and moreover that $\vol(V(H))>\half \vol(G)$.
		
		Let $i$ denote the number of neighbors of $v$ of degree 1, noting that \[i=n-1-v(H)\] since $G$ does not have isolated vertices.  Since $\vol(G)\ge 2i$ and $\vol(V(H))>\half \vol(G)$, we find
		\[n-1-v(H)=i\le \left\lfloor \half \vol(G)\right\rfloor \le \vol(V(H))-1\le v(H)^2-1,\]
		and hence 
		\[v(H)\ge \sqrt{n/2}.\]
		In particular, we may assume $v(H)$ is sufficiently large by taking $n$ to be sufficiently large.
		
		Let $T$ be a spanning tree of $H$, noting that $\Del(T)\le \Del(H)\le \be n$.  Let $C$ be a large constant depending on $\ep$ and define $w:V(T)\to [1,\be n]$ by $w(u)=\deg_H(u)$. We also define $w(S)=\sum_{u\in S} w(u)=\vol_{G-v}{(S)}$ for any $S\subseteq V(T)$.  Observe that \[w(T)=2e(H)\ge v(H)-1\ge \sqrt{n/2}-1,\] and for $n$ sufficiently large in terms of $C$ (and hence in terms of $\ep$), this satisfies $w(T)\ge 2C$.  As such we may apply \Cref{tree partition lemma} to $T$ to obtain subtrees $T'_1,\ldots,T'_t$ as in its statement.  Note that
		\[C t\le \sum_{j=1}^t w(T'_j)=w(T)=2e(H),\]
		and hence \begin{equation} t\le 2e(H)/C.\label{eq:t is small}  \end{equation} 
		
		Let $s\ge 1$ be the largest integer with $w(T_1'\cup \cdots \cup T'_s)\le i+e(H)$; such a (largest) integer must exist since \[w(T_1')\le 3C\be n\le n-2 =i+v(H)-1\le i+e(H),\]
		with the second inequality holding for $\be$ sufficiently small in terms of $C$ and $n$ sufficiently large in terms of $C$.   Let $S=V(T'_1)\cup \cdots \cup V(T'_s)$, noting that $w(S)\le i+e(H)$ by definition and hence
		\begin{align}
			\vol(S)&=\sum_{u\in S} \deg_G(u)=|N(v)\cap S|+\sum_{u\in S} \deg_H(u)=|N(v)\cap S|+w(S) \label{eq:S volume formula} \\ &\le (\deg(v)-i)+i+e(H)=\deg(v)+e(H)= e(G).\nonumber 
		\end{align}
		From this it follows that $h_G\le h_G(S)$ and hence it suffices to upper bound $h_G(S)$.  This will turn out to require us understanding $w(S)$, the size of the cut of $S$, and the relationship between these two quantities.
		
		\begin{claim}
			We have
			\[e_{H}(S,V(H)\sm S)\le 2e(H)/C+e(H)-v(H)\le i+e(H)-3C\be n\le w(S).\]
		\end{claim}
		\begin{proof}
			For the rightmost inequality, we first observe that $s<t$.  Indeed, if instead $s=t$ then we would have $S=V(H)$ which by the conclusion of \eqref{eq:S volume formula} would imply $\vol(V(H))\le \half \vol(G)$, a contradiction to our assumption on $H$.  As such we must have $s<t$, which by the maximality of $s$ implies
			\[w(S)\ge i+e(H)-w(T'_{s+1})\ge i+e(H)-3C\be n.\]
			
			For the leftmost inequality we observe that
			\[e_{H}(S,V(H)\sm S)\le e_T(S,V(H)\sm S)+(e(H)-v(H)+1),\]
			since there are at most $e(H)-v(H)+1$ edges in $H$ which are not in its spanning tree $T$.
			Moreover, because the $T'_1,\ldots,T'_t$ subtrees partition $T$, there are at most $t-1$ edges of $T$ which are not contained in some $T'_i$.  Because $S$ is a union of such subtrees, we must have $e_T(S,V(H)\sm S)\le t-1\le 2e(H)/C-1$ with the last inequality using \eqref{eq:t is small}.  Plugging this into the inequality above gives the desired upper bound on $e_{H}(S,V(H)\sm S)$.
			
			Finally, the middle inequality is equivalent to
			\[2e(H)/C+3C \be n\le i+v(H)=n-1.\]
			Since $e(H)\le (1+\be)n$, we find that for $C$ sufficiently large and then $\be$ sufficiently small and $n$ sufficiently large in terms of this that the inequality holds, proving the claim.
		\end{proof}
		By this claim, we find that the function $\frac{x+e_{H}(S,V(H)\sm S)}{x+w(S)}$ is non-decreasing in $x$.  Using this, the other inequalities of the claim, and the formula for $\vol(S)$ from \eqref{eq:S volume formula} gives
		\begin{align*}h_G\le h_G(S)&=\frac{|N(v)\cap S|+e_{H}(S,V(H)\sm S)}{|N(v)\cap S|+w(S)}\\ &\le \frac{v(H)+e_{H}(S,V(H)\sm S)}{v(H)+w(S)}\\ &\le \frac{v(H)+2e(H)/C+e(H)-v(H)}{v(H)+i+e(H)-3C\be n}=\frac{(1+2/C) e(H)}{n-1+e(H)-3C\be n}.\end{align*}
		Now because $e(H)\le (1+\be)n$ by hypothesis, we see that for $C\be$ sufficiently small and $n$ sufficiently large that this denominator is at least $(2-\gam) e(H)$ for any desired $\gam >0$, and similarly for $C$ sufficiently large the numerator is at most $(1+\gam) e(H)$.  Choosing $\gam$ appropriately gives $h_G\le \half+\ep$, proving the result.
	\end{proof}
	
	We also prove the other result we claimed in the previous section.
	\begin{recalledlem}
		For every $\ep>0$ there exists $n_0$ such that if $G$ is an $n$-vertex graph without isolated vertices with $n\ge n_0$ and $\Del(G)>\half e(G)$, then $G$ is either a star or $h_G\le \frac{1}{2}+\ep$.
	\end{recalledlem}
	
	\begin{proof}[Proof of \Cref{very large degree}]
		
		Let $\be$ be a sufficiently small number in terms of $\ep$ so that the following argument goes through, and in particular we choose $\be$ to be no larger than the $\be$ from \Cref{stability annoying tree case} with respect to this choice of $\ep$. Let $G$ be as in the hypothesis of the lemma with $n$ sufficiently large in terms of $\ep$.

		Let $v$ be a vertex of $G$ of maximum degree, and in view of \Cref{unique connected component} we may assume $G-v$ has a unique non-trivial connected component $H$ with $\vol(V(H))>\half \vol(G)$.  A key observation in our coming argument is the following.
		\begin{claim}\label{componentclaim}
			If $S\sub V(H)$ is such that $H[S]$ has $s$ connected components, then \[e(S,\overline{S})\le e(H)+s.\]
		\end{claim}
		\begin{proof}
			Each edge counted by $e(S,\overline{S})$ is either one of the at most  $|S|$ edges incident to $v$ or an edge in $E(H)\sm E(H[S])$.  Since $e(H[S])\ge |S|-s$ we get
			\[e(S,\overline{S})\le |S|+ e(H)-e(H[S])\le e(H)+s,\]
			giving the claim.
		\end{proof}
		Observe that if \Cref{stability annoying tree case} applies to $G$ then we are done, so we can assume one of its hypotheses fails to hold.  Since $n-1\ge \deg(v)\ge e(G-v)$ by hypothesis we have $e(G-v)\le (1+\be)n$, so the only way \Cref{stability annoying tree case} can fail to apply is if $\Del(G-v)>\be n$.  With this in mind, we define $B=\{u\in V(H): \deg_H(u)\ge \be n\}$ and observe that this set is non-empty and satisfies $|B|\le 2\be^{-1}$ since $e(H)=e(G-v)\le n$.  It follows that for $n$ sufficiently large
		\[\vol(B)\le 2e(B)+|B|+e(B,V(H)\sm B)\le 3|B|^2 +e(H)\le 12\be^{-2}+e(H)\le  \deg(v)+e(H)=e(G),\]
		where this last inequality implicitly used that $n$ is large together with $\deg(v)\ge \half e(G)\ge \half (n-1)$ since $G$ must be connected to have $h_G>0$.  
		
		With this inequality above in mind, we define a set $S\supseteq B$ satisfying $\vol(S)\le \half \vol(G)$ as follows.  We start with $S=B$, which satisfies $\vol(S)\le \half \vol(G)$ by our analysis above.  Iteratively, if there exists a vertex $x\in V(H)\sm S$ which has a neighbor in $S$ and which satisfies $\vol(S\cup \{x\})\le \half \vol(G)$, then we add $x$ to $S$.  Note that at the end of the process we can not have $S=V(H)$ since this would imply $\vol(V(H))\le \half \vol(G)$ which contradicts our assumption on $H$.  Since $S\subsetneq V(H)$ and $H$ is connected, there must exist some $x\in V(H)\sm S$ which is adjacent to $S$, which by hypothesis of us not adding $x$ to $S$ means
		\[\vol(S)>\half \vol(G)-\deg(x)\ge \half \vol(G)-\be n-1,\]
		with this last inequality using that $S$ contains every vertex of $B$ and $\deg(x) \leq\deg_{H}(x)+1$.  We also observe that the number of connected components of $H[S]$ is at most $|B|\le 2\be^{-1}$ by how we defined $S$.  In total by using Claim \ref{componentclaim} we find that
		\[h_G(S)\le \frac{e(H)+2\be^{-1}}{\half \vol(G)-\be n-1}\le \frac{\half e(G)+2\be^{-1}}{e(G)-\be n-1}.\]
		Using that $e(G)\ge n-1$ and that $n$ is sufficiently large in terms of $\be$ shows that this is at most $\half+\ep$, giving the result.
	\end{proof}

	\textbf{Acknowledgments}.
	This material is based upon work supported by the National Science
	Foundation under Grant No. DMS-1928930, while the authors were in
	residence at the Simons Laufer Mathematical Sciences Institute in 
	Berkeley, California, during the Spring 2025 semester. We thank the Institute as well as the organizers of the semester for providing a productive working environment.
	MB is
	supported by a Clarendon Fund Scholarship and a Keble Sloane-Robinson Graduate Scholarship. DGS is supported by the ERC Advanced Grant "Geoscape", and was a recipient of the "Hungarian Scholarship" offered by Rosztoczy Foundation at the time of his research in Berkeley. FS is supported by the Wallenberg AI, Autonomous Systems and Software Program WASP.

	\textbf{AI Declaration}.  The authors originally developed a full proof of \Cref{above 5/9} and a strategy to prove \Cref{stability of K3n} that worked outside a few sporadic cases. 
	Claude's Opus 5 was then prompted by the authors to handle these cases, with it notably providing proofs of \Cref{very large degree} (which is also used in the proof of \Cref{above 5/9}, though an earlier weaker result of the authors suffices for this application), \Cref{stability annoying tree case} and its associated lemmas, and the final proof writeup of \Cref{stability of K3n}. ChatGPT's Astra 6 was then used for proofreading, generating figures and correcting small errors.
	
	\bibliographystyle{amsplain}
	\bibliography{articles}{}
	
	\appendix
	
	\section{Modified Conductance, Proof of Proposition \ref{modified conductance}}\label{app: modified conductance}

	In this section we prove \Cref{modified conductance} in full. For this we proceed in three steps: \begin{itemize}
		\item Construct a graph $G$ with $\hat{h}_G=\frac{p}{q}$ for any rational $\frac{p}{q}\in[0,\frac{1}{2}]$ to prove part $(i)$. 
		\item Show that the complete graph on $n$ vertices $K_n$ has modified conductance $\frac{n}{2(n-1)}$ for any $n\geq 2$, establishing part $(ii)$.
		\item For every graph $G$ on $n$ vertices, we derive an upper bound on $\hat{h}_G$ that depends only on $n$. This bound is monotone in $n$ and converges to $\frac12$ as $n\to\infty$, yielding part~$(iii)$.
	\end{itemize}

	\subsection{Proof of \Cref{modified conductance}$(i)$.} 
	We will prove the result by constructing a family of graphs $G(k,\ell)$ for any $0\leq \ell \leq k$, $k\geq 2$ and showing that their modified conductance has the exact form 
	\begin{equation}\label{eq: construction modified conductances}
		\hat{h}_{G(k,\ell)}=\frac{\ell}{k-1+\ell}.
	\end{equation} 
	
	\Cref{modified conductance}$(i)$ will then follow by the following argument: Let $\frac{p}{q}\in [0,\frac{1}{2}]$ be rational, where $q,p$ are co-prime integers with $p\geq 0, q\geq 1$. Taking $\ell=p, k=q-p+1$ and noticing that the condition $0\leq \ell \leq k$ holds by the assumptions $q\geq 2p$, it will then be the case that 
	\[
	\hat{h}_{G(k,\ell)}=\frac{p}{q-p+1-1+p}=\frac{p}{q}
	\] 
	as required.

	We construct the graphs $G(k,\ell)$ in the following way. Take two sets $A$ and $B$ of size $k$, make both of them cliques, and add $\ell$ pairwise edge-disjoint perfect matchings between the two parts. Such matchings exist whenever $0\leq \ell\leq k$. In this way, every vertex $v$ has degree
	$$
	d(v)=k-1+\ell.
	$$
	
	Now we look for an optimal partition of the vertex set. Suppose $S$ contains $a$ elements from $A$ and $b$ elements from $B$. Let
	$$
	x=e(S\cap A,S\cap B)
	$$
	and $c=a+b$. We may assume that $c\leq k$ by symmetry.
	
	First, we are concerned with $e(S,\overline{S})$. The clique edges crossing the partition contribute
	$$
	a(k-a)+b(k-b),
	$$
	while the edges from the matchings contribute
	$$
	\ell c-2x.
	$$
	By the simplicity of the graph, $x\leq ab$. Hence
	$$
	\begin{aligned}
		e(S,\overline{S})
		&=a(k-a)+b(k-b)+\ell c-2x\\
		&\geq a(k-a)+b(k-b)+\ell c-2ab\\
		&=kc-a^2-b^2+\ell c-2ab\\
		&=c(k+\ell-c).
	\end{aligned}
	$$
	
	Each vertex contributes $k-1+\ell$ to the volume of $S$. Hence,
	$$
	\vol(S)=c(k-1+\ell),
	$$
	$$
	\vol(\overline{S})=(2k-c)(k-1+\ell),
	$$
	and finally
	$$
	e(G)=k(k-1+\ell).
	$$
	
	Now we are ready to give a lower bound on the modified conductance of the set $S$:
	$$
	\begin{aligned}
		\hat{h}_G(S)
		&=\frac{e(S,\overline{S})e(G)}
		{\vol(S)\vol(\overline{S})}\\
		&\geq
		\frac{c(k+\ell-c)k(k-1+\ell)}
		{c(k-1+\ell)(2k-c)(k-1+\ell)}\\
		&=\frac{k(k+\ell-c)}
		{(2k-c)(k-1+\ell)}.
	\end{aligned}
	$$
	
	We claim that an optimal partition for the modified conductance is obtained by taking $S=S_0$ to be the vertex set $A$. It is easy to check that, for this partition,
	$$
	\begin{aligned}
		\hat{h}_G(S_0)
		&=\frac{(k\ell)k(k-1+\ell)}
		{k^2(k-1+\ell)^2}\\
		&=\frac{\ell}{k-1+\ell}.
	\end{aligned}
	$$
	
	It follows that
	$$
	\begin{aligned}
		\hat{h}_G(S)-\hat{h}_G(S_0)
		&\geq
		\frac{k(k+\ell-c)}
		{(2k-c)(k-1+\ell)}
		-\frac{\ell}{k-1+\ell}\\
		&=\frac{k^2+k\ell-kc-2k\ell+\ell c}
		{(2k-c)(k-1+\ell)}\\
		&=\frac{(k-\ell)(k-c)}
		{(2k-c)(k-1+\ell)}\\
		&\geq 0.
	\end{aligned}
	$$
	Indeed, $\ell\leq k$ by the construction and $c\leq k$ by our assumption. Hence, $\{S_0,\overline{S_0}\}$ is an optimal partition, with modified conductance
	$$
	\hat{h}_{G(k,\ell)}=\hat{h}_{G(k,\ell)}(S_0)=\frac{\ell}{k-1+\ell}.
	$$

	
	Thus, equation \ref{eq: construction modified conductances} holds, and by the argument above every rational number in $[0,\frac12]$ occurs as the modified conductance of a graph without isolated vertices. This proves part~$(i)$ of \Cref{modified conductance}.
	
	\begin{rem}
		We note that Proposition~\ref{modified conductance}$(i)$ extends \cite[Proposition~1.2(ii)]{modexpansion} which gave a simpler construction to show that $\hat{h}$ is dense in $(0,1/2)$.
	\end{rem}
	
	\subsection{Proof of \Cref{modified conductance}$(ii)$}
	
	We claim that irrespective of the partitioning set $S$, the modified conductance of any partition of $K_n$ is $$\hat{h}_{K_n}(S)=\frac{n}{2(n-1)}.$$
	
	Let $|S|=k\leq\frac{n}{2}$. To calculate the modified conductance, we can count the required volumes and edge counts easily:
	$$e(G)=\frac{n(n-1)}{2},$$
	$$\vol(S)=k(n-1),$$ $$\vol(\overline{S})=(n-k)(n-1),$$ and finally, $$e(S,\overline{S})=k(n-k).$$
	Hence,
	$$\begin{aligned}
		\hat{h}_{K_n}(S)&=\frac{e(S,\overline{S})e(G)}
		{\vol(S)\vol(\overline{S})}\\
		&=\frac{k(n-k)n(n-1)}{2k(n-1)(n-k)(n-1)}\\&=\frac{n}{2(n-1)},
	\end{aligned}$$
	exactly as claimed. This proves part~$(ii)$ of \Cref{modified conductance}.

	\subsection{Proof of \Cref{modified conductance}$(iii)$}
	
	Suppose the graph $G$ has $m$ edges, $n$ vertices, and minimum degree $\delta$. 
	
	We take $S$ to consist of a vertex of degree $\delta$ to get an upper bound on $\hat{h}_G$. Then
	$$
	\hat{h}_G
	\leq \hat{h}_G(S)
	=\frac{\delta m}{\delta(2m-\delta)}
	=\frac{1}{2(1-\frac{\delta}{2m})}.
	$$
	Noticing that 
	\begin{align*}
		\delta n &\leq \sum_{v\in G}d_{v}=2m \\
		&\Rightarrow\frac{\delta}{2m}\leq \frac{1}{n}
	\end{align*}
	we get
	\begin{align}
		\hat{h}_G
		\leq
		\frac{1}{2(1-\frac{1}{n})}
		=\frac{1}{2}+\frac{1}{2(n-1)}.
	\end{align}
	In particular, for every $\varepsilon>0$ there are only finitely many graphs with
	$$
	\hat{h}_G>\frac{1}{2}+\varepsilon.
	$$
	This proves part~$(iii)$ of \Cref{modified conductance}.

	\section{Balanced Partitions, proof of Propositions~\ref{prop:degbound} and \ref{above 3/4}}\label{app: balanced partitions}
	It is possible to prove Propositions~\ref{prop:degbound} and \ref{above 3/4} using random partitioning techniques similar to our proof of \Cref{above 5/9}(iii).  Here we give proofs using an alternative technique which may be of independent interest.

	\subsection{Balanced Partition Basics}
	
	Our main tool is the following.
	
	\begin{defn}\emph{
			For a graph $G$, we say that a partition $V_1\cup \cdots \cup V_k$ of $V(G)$ is an \textit{$r$-balanced $k$-partition} if for any distinct indices $i_1,\ldots,i_r\in [k]$, we have $\sum_{a=1}^r \vol(V_{i_a})\le \half \vol(G)$.}
	\end{defn}
	
	In other words, a balanced partition is one where no small number of parts makes up a substantial proportion of the volume.  We allow for some of the $V_i$ sets to be empty in this definition.
	
	\begin{prop}\label{proposition balanced implies conductance}
		If $G$ is a graph without isolated vertices which has an $r$-balanced $k$-partition for $1\le r<k$, then it has conductance at most $\frac{k-r}{k-1}$.
	\end{prop}
	\begin{proof}    
		Let $V_1\cup \cdots \cup V_k$ be the $r$-balanced $k$-partition guaranteed by the proposition.  For each $R\sub [k]$ we define  $V_R=\bigcup_{i\in R} V_i$.  
		
		Let $\mathbf{R}\sub [k]$ be a uniform random subset of size $r$ and let $e'(G)$ be the number of edges of $G$ which do not lie entirely in some $V_i$ set.  Linearity of expectation implies \[\E[\vol(V_{\mathbf{R}})]=\frac{2r}{k} e(G),\qquad \E[e(V_{\mathbf{R}},\overline{V}_{\mathbf{R}})]=\frac{2r(k-r)}{k(k-1)} e'(G).\]  
		We claim that deterministically \[h_G \vol(V_{\mathbf{R}})\le e(V_{\mathbf{R}},\overline{V}_{\mathbf{R}}).\]
		Indeed this is trivial if $V_{\mathbf{R}}=\emptyset$.  Otherwise, the $r$-balanced $k$-partition guarantees $0<\vol(V_{\mathbf{R}})\le e(G)$, and hence $h_G\le h_G(V_{\mathbf{R}})$ which rearranging the definition of gives the claimed inequality.
		
		Taking expectations on both sides of the claimed inequality and using our formulas above imply
		\[h_G\le \frac{\frac{2r(k-r)}{k(k-1)} e'(G)}{\frac{2r}{k} e(G)}\le \frac{k-r}{k-1},\]
		with this last inequality using $e'(G)\le e(G)$.
	\end{proof}
	
	We will use a greedy algorithm to construct balanced partitions.  Intuitively, this algorithm works by starting with initially empty sets $V_1,\ldots,V_k$ and then iteratively adding the highest degree unassigned vertex $x\in V(G)$ to the part that currently has the smallest volume.  More precisely, we consider the following.
	
	\begin{defn}\emph{
			Given a graph $G$ and integer $k\ge 1$, we define the \textit{greedy $k$-partition} $V_1,\ldots,V_k$ of $G$ as follows.  Let $x_1,\ldots,x_n$ be an ordering of the vertices of $G$ such that $\deg(x_1)\ge \cdots \ge \deg(x_n)$ and let $V_1^{(0)},\ldots,V_k^{(0)}$ denote $k$ copies of the empty set.  Iteratively given that $V_1^{(t-1)},\ldots,V_k^{(t-1)}$ have been defined, we let $i$ be an arbitrary index such that $\vol(V_i^{(t-1)})=\min_{i'} \vol(V_{i'}^{(t-1)})$ and define $V_{i'}^{(t)}=V_{i'}^{(t-1)}$ for $i'\ne i$ and $V_i^{(t)}=V_i^{(t-1)}\cup \{x_t\}$.  Finally, we set $V_i:=V_i^{(n)}$ as our desired partition of $G$.} 
	\end{defn}
	
	The key property of the greedy partition $V_1,\ldots,V_k$ is that the volume of each $V_i$ with $|V_i|\ge 2$ is not significantly larger than the volume of any other $V_j$ set.  The following simple lemma captures this intuition more precisely.
	
	\begin{lem}\label{lemma greedy key property}
		If $V_1,\ldots,V_k$ is the greedy $k$-partition of a graph $G$, then for all $i, j$ with $|V_i|\ge 2$, we have
		\[\vol(V_i)\le \frac{|V_i|}{|V_i|-1}\vol(V_j).\]
	\end{lem}
	\begin{proof}
		Let $x_1,\ldots,x_n$ be an ordering of the vertices of $G$ in decreasing order of their degrees.  Let $t$ be the largest integer such that $x_t\in V_i$, meaning that $V_i=V_i^{(t)}$.  By definition of the greedy process, we must have
		\[\vol(V_i)-\deg(x_t)=\vol(V_i^{(t-1)})\le \vol(V_j^{(t-1)})\le \vol(V_j).\]
		By hypothesis we have $|V_i^{(t-1)}|=|V_i|-1>0$, and observe by the ordering of the vertices that $x_t$ has degree at most that of every vertex in $V_i^{(t-1)}$.  In particular, the degree of $x_t$ is at most the average degree of the vertices in this set, meaning
		\[\deg(x_t)\le \frac{\vol(V_i^{(t-1)})}{|V_i^{(t-1)}|}\le \frac{\vol(V_j)}{|V_i^{(t-1)}|}=\frac{\vol(V_j)}{|V_i|-1}.\]
		Combining this with the inequality above gives the desired result.
	\end{proof}
	
	As a warmup, we use these ideas to show that graphs without very large maximum degrees have conductance at most roughly 1/2.
	
	\begin{proof}[Proof of \Cref{prop:degbound}]
		Recall that we wish to prove that every graph without isolated vertices has $h_G\le \half+4\sqrt{\frac{\Del(G)}{e(G)}}$.  The result is trivial if $\sqrt{\frac{\Del(G)}{e(G)}}\ge \frac{1}{8}$, so from now on we assume the opposite inequality holds.  In this case, we aim to prove the result by constructing a $(k,r)$-balanced partition with $r=\lceil \frac{1}{8}\sqrt{\frac{\vol(G)}{\Delta(G)}}\rceil$ and $k=2r+1$; we note for later that our assumption implies \[ \frac{1}{8} \sqrt{\frac{\vol(G)}{\Delta(G)}}\le r\le \frac{1}{4} \sqrt{\frac{\vol(G)}{\Delta(G)}}\]  Take the $k$-greedy partition and consider the part $V_i$ with largest volume.  If $\vol(V_i)\le \frac{1}{2r}\vol(G)$ then this is an $r$-balanced $k$-partition and hence \Cref{proposition balanced implies conductance} implies
		\[h_G\le \frac{k-r}{k-1}=\half+\frac{1}{2r}\le \half+4\sqrt{\frac{\Delta(G)}{\vol(G)}},\]
		which in particular implies the result since $e(G)\le \vol(G)$.
		As such, we may assume from now on that $\vol(V_i)>\frac{1}{2r} \vol(G)$, which together with the trivial inequality $\vol(V_i)\le \Delta(G) |V_i|$ implies \[|V_i|>\frac{1}{2r \Delta(G)} \vol(G)\ge 2 \sqrt{\frac{\vol(G)}{\Delta(G)}}.\]
		Let $j$ be such that $V_j$ has smallest volume.
		\begin{claim}
			It suffices to show $ r\frac{\vol(V_i)}{\vol(V_j)}\le k-r$.
		\end{claim}
		\begin{proof}
			Let $R\sub [k]$ be an arbitrary set of size $r$.  Assuming the condition of the claim and using that $V_i,V_j$ are sets with maximum and minimum volume, we find
			\[\vol(\bigcup_{i'\in R} V_{i'})\le r \vol(V_i)\le (k-r)\vol(V_j)\le \vol(\bigcup_{j'\notin R} V_{j'}),\]
			and by adding $\vol(\bigcup_{i'\in R} V_{i'})$ to both sides of the inequality this implies $\vol(\bigcup_{i'\in R} V_{i'})\le \half \vol(G)$.  We conclude that this partition is an $r$-balanced $k$-partition which again gives the desired bound on $h_G$.
		\end{proof}
		By \Cref{lemma greedy key property} and our lower bound on $|V_i|$ above, we find
		\[\frac{\vol(V_i)}{\vol(V_j)}\le 1+\frac{1}{2\sqrt{\frac{\vol(G)}{\Delta(G)}}-1}\le 1+\sqrt{\frac{\Del(G)}{\vol(G)}}\le 1+\frac{1}{r}=\frac{k-r}{r}.\]
		The result follows by the claim.
	\end{proof}
	
	\subsection{Towards Conductance 3/4}
	Using similar ideas, it is easy to show a graph $G$ will have a 2-balanced 5-partition (and hence conductance at most $\frac{5-2}{5-1}=\frac{3}{4}$) whenever $|V_i|\ge 3$ for every set $V_i$ from the greedy 5-partition.  Having $|V_i|=1$ can only happen if $G$ contains a vertex of very large degree, which can be handled by \Cref{very large degree}.  As such, the only case to be cautious of is if $|V_i|=2$ for some $i$, and even in this case we only need to be concerned if $\vol(V_i)$ is quite large.  The following technical lemma shows that such graphs have a relatively small number of edges.
	
	\begin{lem}\label{V1 control}
		Let $G$ be a graph without isolated vertices whose $5$-greedy partition $V_1,\ldots,V_5$ with $\vol(V_1)\ge \vol(V_2)\ge \cdots  \ge \vol(V_5)$ satisfies the following properties:
		\begin{itemize}
			\item[(i)] $|V_1|=2$.
			\item[(ii)] $\vol(V_{1})>1.5\min_{i} \vol(V_i)$.
			\item[(iii)] $\vol(V_1)>\frac{1}{4}\vol(G)$.
		\end{itemize}
		Then $e(G)\le 55$.
	\end{lem}
	\begin{proof}
		Let $x_1,x_2\ldots$ be an ordering of the vertices of $G$ in decreasing order of their degrees, and recall for this proof that $V_i^{(t)}$ denotes the $i$th set of our greedy partition when we have assigned the first $t$ vertices of $G$ to these parts.
		
		Let $t$ denote the smallest integer such that $V_{1}^{(t)}=V_{1}$.  That is, $x_t$ is the last vertex to be added to $V_{1}$ during the greedy process, which means $V_1=\{x_s,x_t\}$ for some $s<t$.  Observe that
		\begin{equation}\vol(V_i)\ge \vol(V_i^{(t-1)})\ge \deg(x_s)\ \ \ \ \ \forall i\label{clm.splus1_before_xt}\end{equation}
		since adding $x_t$ to $V_{1}^{(t-1)}$ during the greedy process implies $\vol(V_i^{(t-1)})\ge \vol(V_{1}^{(t-1)})=\deg(x_s)$.  Our proof will work by analyzing the volume of the set
		\[T:=\bigcup_{i=1}^5 V_i^{(t)}=\{x_1,\ldots,x_t\}.\]
		We begin with an upper bound.
		\begin{claim}\label{clm.Tvol_ub}
			We have
			\[\vol(T)\le e(G)+\binom{t}{2}.\]
		\end{claim}
		\begin{proof}
			Indeed, $\vol(T)=\sum_{i=1}^t \deg(x_i)$ counts the number of edges incident to $\{x_1,\ldots,x_t\}$ with edges incident to two such vertices counted twice.  The number of edges counted twice in this way is trivially at most $\binom{t}{2}$, and the number of edges counted once is trivially at most $e(G)$, giving the bound.
		\end{proof}
		We next prove our lower bound.
		\begin{claim}\label{clm.Tvol_lb}
			We have 
			\[\vol(T)> \frac{3}{4} \vol(G).\]
		\end{claim}
		\begin{proof}
			By \eqref{clm.splus1_before_xt} we have
			\[\vol(T)=\vol\left(\bigcup_{i=1}^5 V_i^{(t-1)}\cup \{x_t\}\right)\ge 5\deg(x_s)+\deg(x_t).\]
			On the other hand, using $\deg(x_s) \ge \deg(x_t)$ from the ordering of the $x_i$ vertices and that $\vol(V_1)>\frac{1}{4} \vol(G)$ by hypothesis, we find $\deg(x_s)>\frac{1}{8} \vol(G)$, and hence by the above
			\[\vol(T)\ge 5\deg(x_s)+\deg(x_t)> \frac{1}{2}\vol(G)+\deg(x_s)+\deg(x_t)=\frac{1}{2}\vol(G)+\vol(V_1)>\frac{3}{4} \vol(G),\]
			proving the claim.
		\end{proof}
		Combining the bounds of Claims~\ref{clm.Tvol_ub} and~\ref{clm.Tvol_lb} and using $\vol(G)=2 e(G)$ gives
		\[e(G)<2 \binom{t}{2}.\]
		
		If $t\le 8$ then this immediately gives the result, so we can assume from now on that $t\ge 9$ where we will need to be more careful in our analysis.  In particular, we need the following.
		\begin{claim}\label{claim at most 2}
			For all $i$ we have $|V_i^{(t)}|\le 2$.
		\end{claim}
		\begin{proof}
			Assume for contradiction that this failed for some $i$.  Since every vertex of $V_i^{(t)}$ has degree at least $\deg(x_t)$ by how we ordered our vertices, this implies 
			\[\vol(V_i)\ge  \vol(V_i^{(t)})\ge 3 \deg(x_t).\]
			By (ii) and \eqref{clm.splus1_before_xt},
			\[\deg(x_s)+\deg(x_t)=\vol(V_{1}^{(t)})=\vol(V_{1})>1.5 \min_{i'}\vol(V_{i'}^{(t)})\ge 1.5 \deg(x_s),\]
			which means $\deg(x_s)< 2 \deg(x_t)$.   Combining this with the first inequality of this claim implies $\vol(V_i)>\deg(x_s)+\deg(x_t)=\vol(V_{1})$, a contradiction to $V_1$ being the set of largest volume.
		\end{proof}
		It follows from this claim that $t=|\bigcup_{i=1}^5 V_i^{(t)}|\le 10$, so in total we have $t\in \{9,10\}$.  Moreover, the sets of size exactly 2 satisfy the following crucial property.
		\begin{claim}\label{claim equals 2}
			If $|V_i^{(t)}|=2$ then $V_i=V_i^{(t)}$.
		\end{claim}
		\begin{proof}
			Let $i$ be such that $|V_i^{(t)}|=2$, say with $V_i^{(t)}=\{x_a,x_b\}$.  We know the claim holds for $i=1$ by definition of $t$, so assume $i\ne 1$.  This implies $V_i^{(t-1)}=V_i^{(t)}$, and since $x_t$ was not added to $V_i^{(t-1)}$ during the greedy process, we have \[\deg(x_a)+\deg(x_b)=\vol(V_i^{(t-1)})\ge \vol(V_1^{(t-1)})=\deg(x_s).\]  The only way to have $|V_i|>|V_i^{(t)}|$ is if $\vol(V_i^{(t)})\le \min_{i'} \vol(V_{i'})$, as otherwise some other set would always have vertices added to it instead of $V_i$ during the greedy process.  By hypothesis of the lemma this would imply
			\[1.5(\deg(x_a)+\deg(x_b))\le 1.5\min_{i'} \vol(V_{i'})<\vol(V_1)=\deg(x_s)+\deg(x_t)\le \deg(x_a)+\deg(x_b)+\deg(x_t).\]
			This implies $2\deg(x_t)>\deg(x_a)+\deg(x_b)$, but this is impossible since by definition of $x_a,x_b\in V_i^{(t-1)}$ we have $\deg(x_a),\deg(x_b)\ge \deg(x_t)$.  We conclude that $\vol(V_i^{(t)})>\min_{i'}\vol(V_{i'})$ and hence that $V_i=V_i^{(t)}$ as desired.
		\end{proof}
		Now consider the case that $t=10$.  By \Cref{claim at most 2} this is only possible if $|V_i^{(t)}|=2$ for all $i$, which by \Cref{claim equals 2} is only possible if $t=v(G)$.  In this case \Cref{clm.Tvol_ub} implies
		\[\vol(G)=\sum_{i=1}^t \deg(x_i)\le e(G)+{\binom{10}{2}},\]
		meaning $e(G)\le 45$.  If instead $t=9$ then a similar analysis implies we must have $|V_i^{(t)}|=|V_i|=2$ for exactly $4$ sets and with, say, $|V_j^{(t)}|=1$.  By \eqref{clm.splus1_before_xt},
		\[\vol(V_j)=\vol(V_j^{(t)})+\sum_{i>t} \deg(x_i)\ge \deg(x_s)+\sum_{i>t} \deg(x_i).\]
		Because $\vol(V_1)=\deg(x_s)+\deg(x_t)$ is the maximum volume, this implies $\deg(x_t)\ge \sum_{i>t} \deg(x_i)$, which in turn implies
		\[\sum_{i=1}^t \deg(x_i)\ge t \deg(x_t)\ge t \sum_{i>t} \deg(x_i)=t \vol(G)-t\sum_{i=1}^t \deg(x_i).\]
		Rearranging and using $t=9$ gives 
		\[\frac{9}{10}\vol(G) \le \sum_{i=1}^t \deg(x_i)\le e(G)+\binom{9}{2},\]
		or equivalently $e(G)\le 45$, giving the result.
	\end{proof}
	
	We can now use this lemma to show most graphs have a 2-balanced 5-partition.
	
	\begin{lem}\label{lemma 5 partition}
		If $G$ is a graph with $\Del(G)\le \half e(G)$ and $e(G)\ge 56$, then $G$ has a 2-balanced 5-partition.
	\end{lem}
	\begin{proof}
		Let $V_1,\ldots,V_5$ be the 5-greedy partition of $G$, and without loss of generality let us assume $\vol(V_1)\ge \cdots \ge \vol(V_5)$.   If $\vol(V_1)\le \frac{1}{4}\vol(G)$ then the partition is 2-balanced since the sum of any two parts has volume at most $\half \vol(G)$.  As such, we can assume $\vol(V_1)> \frac{1}{4}\vol(G)$, which by our hypothesis of $\Del(G)\le \frac{1}{4}\vol(G)$ implies $|V_1|\ge 2$.
		
		We claim that $\vol(V_1)\le 1.5 \min_i \vol(V_i)$.  Indeed, if $|V_1|= 2$ then this follows from \Cref{V1 control} since we assumed $e(G)\ge 56$.  Otherwise, $|V_1|\ge 3$ and this follows from \Cref{lemma greedy key property}.
		
		With this claim in mind, we have
		\[\vol(V_1)+\vol(V_2)\le 2\vol(V_1)\le 3 \min_{i} \vol(V_{i})\le \sum_{i=3}^5 \vol(V_i)=\vol(G)-\vol(V_1)-\vol(V_2),\]
		and this is equivalent to saying that the volume of the two largest parts $V_1,V_2$ is at most $\half \vol(G)$, proving that this partition is balanced.
	\end{proof}
	
	We can upgrade this result by a finite case analysis.
	
	\begin{cor}\label{partitions exist}
		If $G$ is a graph with $\del(G)\ge 2$ and $\Del(G)\le \half e(G)$, then $h_G\le \frac{3}{4}$.
	\end{cor}
	\begin{proof}[Sketch of Proof]
		\Cref{lemma 5 partition} together with \Cref{proposition balanced implies conductance} verifies this (even without the extra $\del(G)\ge 2$ condition) for every graph except those with $e(G)\le 55$.  To handle graphs with fewer edges, we observe that whether a graph has a 2-balanced 5-partition depends only on the degree sequence of $G$ (since such a partition only cares about the degrees of the vertices in each $V_i$ and not about where any of the edges of the graph are).
		
		Motivated by this, one can generate using a basic computer all degree sequences corresponding to graphs with $\del(G)\ge 2$, $\Del(G)\le \half e(G)$, and $e(G)\le 55$; and then verify whether the greedy 5-partition yields a 2-balanced 5-partition.  This procedure works for all but 35 exceptional degree sequences, showing that all other graphs besides these have conductance at most $\frac{3}{4}$.  Amongst these 35 degree sequences, one can further check that for 34 of them the greedy 7-partition yields a 3-balanced 7-partition, showing that all graphs with these degree sequences in fact have conductance at most $\frac{2}{3}$.
		
		The only remaining exceptional degree sequence is $(5,3,3,3,3,3)$.  The unique graph which achieves this is the wheel graph on 6 vertices, since after deleting the dominating vertex of degree 5 one is left with a 5-vertex 2-regular graph which must be a 5-cycle.  For this particular graph, taking $S$ to be three consecutive vertices along the cycle gives $\vol(S)=9<10=e(G)$ and $e(S,\overline{S})=5$, so $h_G\le \frac{5}{9}$.  In total then we conclude every graph as in the hypothesis has conductance at most $\frac{3}{4}$, proving the result.
	\end{proof}
	
	We emphasize that one can prove this same result without the additional $\del(G)\ge 2$ assumption via a more cumbersome finite case analysis.  In either case, however, it remains for us to handle graphs with $\Del(G)>\half e(G)$.  For large $n$ this is done in \Cref{very large degree}, but we now need a sharper result which holds for all $n$.  We will do this with a more delicate argument which requires us to work with graphs satisfying $\del(G)\ge 2$,  and because of this there is no additional harm in requiring this condition in \Cref{partitions exist}.
	\subsection{Graphs with Large Degrees and \Cref{above 3/4}}
	
	As noted above, we prove a variant of \Cref{very large degree} without the $n_0$ large constraint under the additional hypothesis of $G$ having minimum degree at least 2.
	
	\begin{lem}\label{3/4 min degree 2}
		If $G$ is a graph with $\del(G)\ge 2$, $\Del(G)>\half e(G)$, and $h_G>\frac{3}{4}$, then $G\cong K_3$.
	\end{lem}
	\begin{proof}
		We prove this through a series of claims.
		
		\begin{claim}
			There exists a vertex $v\in V(G)$ such that $\deg(v)=v(G)-1$ and $G-v$ is a tree~$T$. 
		\end{claim}
		\begin{proof}
			Let $v$ be a vertex of maximum degree.  Having $\del(G)\ge 2$ implies that $G$ is not a star and that every connected component of $G-v$ is non-trivial, so by \Cref{unique connected component} and $h_G>\frac{3}{4}>\half$ it must be that $G-v$ is connected.  This means there are at least $v(G)-2$ edges which are not incident to $v$.  If $\deg(v)=\Del(G)\le v(G)-2$ or if $G-v$ has at least $v(G)-1$ edges then $\Del(G)\le \half e(G)$, a contradiction.  As such, we must have $\deg(v)=v(G)-1$
			and $G-v$ is connected with exactly $v(G)-2$ edges, i.e.\ $G-v$ is a tree, proving the claim.
		\end{proof}
		\begin{claim}
			There does not exist an edge $xy$ of $T$ such that the two components $S,S'$ of $T-xy$ have at least 2 vertices.
		\end{claim}
		\begin{proof}
			If such an edge did exist with, say, $|S|\le |S'|$, then since $\bar{S}=S'\cup \{v\}$ we have,
			\begin{align*}\vol_G(S)&=e_G(S,v)+e_G(S,S')+2e_G(S)=|S|+1+2(|S|-1)=3|S|-1,
			\end{align*}    
			where we used that $e_G(S)=e_T(S)$ and that $S$ induces a subtree of $T$ and hence has $|S|-1$ internal edges.
			Then since $|S|\leq |S'|$ we have $|S|\leq \half |S\cup S'|$ and thus,
			\begin{align*}\vol_G(S)& = 3|S|-1 \le \frac{3}{2}|S\cup S'|-1=\frac{3}{2}(v(G)-1)-1\le 2v(G)-3=e(G).\end{align*}

			From this it follows that 
			\[h_G\le h_G(S)=\frac{|S|+1}{3|S|-1} \le
			\frac{3}{5},\]
			
			a contradiction to our bound on $h_G$.
		\end{proof}
		This latter claim implies that every edge of $T$ contains a leaf and hence that $T$ is a star, say with center $x$ and leaves $y_1,\ldots,y_\ell$.  If $\ell=1$ then $G\cong K_3$, so from now on we may assume $\ell\ge 2$.  
		
		Let $S=\{x,y_1,\ldots,y_{\lfloor \ell/2\rfloor}\}$. Then we have
		\[e_G(S,\overline{S})=e_T(S, \overline{S}\backslash\{v\})+e_G(S,v)=\left\lceil\frac{\ell}{2} \right\rceil + \left(\left\lfloor \frac{\ell}{2} \right\rfloor +1\right) =\ell+1\] 
		and since $v$ is adjacent to all vertices in $T$, $\deg_G(x)=\deg_T(x)+1=\ell+1$ and similarly for each $y_i$ a leaf in $T$, we have $\deg_G(y_i)=2$. Thus,
		$\vol_G(S)=\ell+1+2\lfloor \ell/2\rfloor \le 2\ell+1= e(G)$, and hence
		\[h_G\le h_G(S)=\frac{\ell+1}{\ell+1+2\lfloor \ell/2\rfloor}\le \frac{\ell+1}{2\ell}\le \frac{3}{4},\]
		with this last step using $\ell\ge 2$.  This contradicts our assumption on $h_G$ so we must have $G\cong K_3$, proving the result.
	\end{proof}
	
	It remains for us to replace the condition $\del(G)\ge 2$ with the weaker condition that $G$ has no isolated vertices, i.e.\ that $\del(G)\ge 1$.  Intuitively, vertices of degree 1 in $G$ should only help us in showing that $G$ has small conductance due to the following.

	\begin{lem}\label{cutting off leaves}
		If $G$ is a graph without isolated vertices and $G'$ is a graph obtained by adding a degree 1 vertex to $G$, then $h_{G'}\le h_G$.
	\end{lem}
	\begin{proof}
		Let $S$ be a set of vertices in $G$ with $h_G(S)=h_G$ and of volume at most $e(G)$.  Let $u$ be the added degree $1$ vertex of $G'$, adjacent to vertex $v$.
		
		First, if $v\notin S$ then \[\vol_{G'}(S)=\vol_G(S)\le \half \vol(G)\le \half[ \vol(G)+2]=\half \vol(G'),\]
		using that no degrees of vertices in $S$ changed by introducing $u$, which also implies $e_{G'}(S,\overline{S})=e_G(S,\overline{S})$.  As such, $S$ is a set with at most half the volume of $G'$ which shows $h_{G'}\le h_{G'}(S)=h_G(S)=h_G$, proving the bound in this case. 
		
		Now assume $v\in S$.  In this case define the set $S'=S\cup \{u\}$.  Note that $e_{G'}(S',\overline{S}')=e_G(S,\overline{S})$ and that $\vol_{G'}(S')=\vol_G(S)+2\ge \vol_G(S)$.  If $\vol_{G'}(S')\le \half \vol(G')$ then this proves $h_{G'}\le h_G$, so we may instead assume \[\vol_G(S)+2=\vol_{G'}(S')> \half \vol(G')=\half \vol(G)+1.\]
		By definition $\vol_G(S)\le \half \vol(G)$, and $\vol(G)=2e(G)$ is always an even integer, hence the inequality above is only possible if $\vol_G(S)=\frac{1}{2}\vol(G)$.  Now consider $\tilde{S}:=V(G)\sm S$ instead of $S$ as our base set of the same volume and conductance. Since $v\notin \tilde{S}$, applying the first case of the analysis yields $h_{G'}\le h_{G'}(\tilde{S})=h_G(\tilde{S})=h_G$, concluding the proof. 
	\end{proof}

	Combining this with the basic fact \Cref{equals 1} on which graphs have $h_G=1$ gives the following.
	
	\begin{prop}\label{min degree 2 suffices}
		If there exists no graph $G$ with $\del(G)\ge 2$ and $h_G\in (\frac{3}{4},1)$, then there exists no graph $G$ with $\del(G)\ge 1$ and $h_G\in (\frac{3}{4},1)$.
	\end{prop}
	
	\begin{proof}
		Suppose for contradiction that there were a graph with $\del(G) \ge 1$ and $h_G\in (\frac{3}{4},1)$. 
		
		\begin{claim}
			The graph $G$ is connected and contains a cycle.
		\end{claim}
		\begin{proof}
			If $G$ is disconnected then $h_G=0$, so we may assume $G$ is connected.  Assume for contradiction that $G$ was connected but did not have a cycle, meaning $G$ is a tree.  Because $h_G\ne 1$, the graph $G$ is not a star so there exists some edge $xy$ such that neither $x$ nor $y$ is a leaf.  The graph $G-xy$ has two connected components, and we let $S$ denote the component with smaller volume so that $\vol(S)\le \half \vol(G)$.  Observe that $e(S,\overline{S})=1$ due to the edge $xy$ and that $e(S)=|S|-1$ since $S$ induces a subtree of $G$. It follows that
			\[h_G\le h_G(S)=\frac{1}{1+2(|S|-1)}\le\frac{1}{3},\]
			with the last inequality using $|S|\ge 2$ since neither $x$ nor $y$ are leaves.  This contradicts $h_G\in (\frac{3}{4},1)$, proving the claim. 
		\end{proof}
		Let $G_0=G$ and iteratively while $G_i$ has a vertex $v_i$ of degree at most $1$ we define $G_{i+1}=G_i-v_i$.  Let $G_t$ be the final graph obtained in this process, noting that $G_t\ne \emptyset$ since $G_t$ will contain every cycle of $G$, and hence $\del(G_t)\ge 2$.  
		
		Note that $h_{G_t}\ge h_G> \frac{3}{4}$ by \Cref{cutting off leaves}. Thus, since $\del(G_t)\ge 2$, the hypothesis of the proposition implies $h_{G_t}=1$ and hence by \Cref{equals 1} 
		we have $G_t\cong K_3$.  We can not have $G=G_0=G_t\cong K_3$ since $h_G\ne 1$, so $t\ge 1$.  Because $G$ is connected, it must be that $G_{t-1}$ is $K_3$ together with a vertex of degree 1 attached to one of the vertices.  One can check that $h_{G_{t-1}}=\half$, a contradiction since by \Cref{cutting off leaves} we have $h_{G_{t-1}}\ge h_G>\frac{3}{4}$. We 
		conclude that no such graph $G$ exists, proving the result.     
	\end{proof}
	
	We now complete the proof of our result.
	
	\begin{proof}[Proof of \Cref{above 3/4}]
		Recall that we aim to show that $h_G\notin (\frac{3}{4},1)$ for any graph $G$ without isolated vertices.  In view of \Cref{min degree 2 suffices} it suffices to do this for graphs $G$ with minimum degree at least 2.   If $\Del(G)>\half e(G)$ then this follows from
		\Cref{3/4 min degree 2}, and otherwise it follows from
		\Cref{partitions exist}, proving the result.
	\end{proof}

\end{document}